\documentclass[11pt, notitlepage]{article}
\usepackage{amssymb,amsmath,comment}
\usepackage{amsthm}
\catcode`\@=11 \@addtoreset{equation}{section}
\def\thesection{\arabic{section}}

\def\theequation{\thesection.\arabic{equation}}
\catcode`\@=12
\usepackage{colortbl}
\usepackage{hyperref}
\usepackage[mathscr]{eucal}
\usepackage{epsf}
\usepackage{esint}
\usepackage{a4wide}

\DeclareMathOperator*{\osc}{osc}
\DeclareMathOperator*{\supp}{supp}
\allowdisplaybreaks[4]
\newcommand{\N}{\mathbb{N}}
\newcommand{\R}{\mathbb{R}}

\newcommand{\De} {\Delta}

\newcommand{\noi} {\noindent}

\newcommand{\mb} {\mathbb}

\newcommand{\Tail} {\mathrm{Tail}}

\usepackage[all]{xy}
\catcode`\@=11
\def\theequation{\@arabic{\c@section}.\@arabic{\c@equation}}
\catcode`\@=12

\newtheorem{Theorem}{Theorem}[section]
\newtheorem{Lemma}[Theorem]{Lemma}

\newtheorem{Corollary}[Theorem]{Corollary}
\newtheorem{Remark}[Theorem]{Remark}
\newtheorem{Definition}[Theorem]{Definition}

\begin{document}

{\vspace{0.01in}}

\title{Regularity theory for nonhomogeneous nonlocal equations with degenerate weights}

\author{Sanjit Biswas\footnote{Department of Mathematics, Indian Institute of Science Education and Research, Pune, 411008, Maharashtra, India, Email: sanjitbiswas410@gmail.com } \,\,and Prashanta Garain\footnote{ Department of Mathematical Sciences, Indian Institute of Science Education and Research, Berhampur, 760003, Odisha, India, Email: pgarain92@gmail.com}}

\maketitle

\begin{abstract}\noindent
In this article, we establish regularity results for the following class of purely nonlocal weighted quasilinear equations induced by the fractional $p$-Laplace operator with Muckenhoupt $A_p$ weights $w$, that is
$$
(-\Delta_{p,w})^s\,u=\mathcal{F}(x,u)\text{ in }\Omega,
$$
where $(-\Delta_{p,w})^s$ is the weighted fractional $p$-Laplace operator and $\Omega\subset \mathbb{R}^n$ is a bounded domain with $n\geq 2$, and the parameters $s\in(0,1)$,\, $p\in(1,\infty)$. We provide sufficient conditions on the nonhomogeineity $\mathcal{F}$ to deduce regularity results including local boundedness, Harnack inequalities, local H\"older continuity, and semicontinuity properties. These results significantly advances the regularity theory for nonlocal weighted equations by addressing the nonhomogeneous setting and establishing new weak Harnack inequalities and semicontinuity results even for the associated homogeneous equation. Our approach is based on the De-Giorgi-Moser theory.    
\end{abstract}

\maketitle

\noi {Keywords: Fractional $p$-Laplace equations, Muckenhoupt $A_p$-weights, nonhomogeneous equations, local boundedness, H\"older continuity, Harnack inequality, weak Harnack inequality, semicontinuity.}

\noi{\textit{2020 Mathematics Subject Classification: 35R11, 35B65, 35J92, 35R09.}

\bigskip

\tableofcontents

\section{Introduction and main results}

\subsection{Introduction}

In this article, we establish regularity results for weak solutions to a class of purely nonlocal weighted quasilinear equations of the form
\begin{align}\label{ME}
    (-\Delta_{p,w})^su=\mathcal{F}(x,u)
    \quad \text{in }\Omega,
\end{align} 
where $\Omega\subset\mathbb{R}^n$ is a bounded domain with $n\geq 2$, $0<s<1<p<\infty$, and $w$ belongs to the Muckenhoupt class of weights $A_p$. More precisely, we provide sufficient condition on the nonhomogeneity $\mathcal{F}$ to establish local boundedness, local H\"older continuity, Harnack inequalities and semicontinuity properties. Unless otherwise mentioned, throughout the rest of the paper, the nonhomogeneous term
$\mathcal{F}:\Omega\times\mathbb{R}\to\mathbb{R}$ is assumed to satisfy the following hypothesis:
\begin{align}\label{F}
    |\mathcal{F}(x,\xi)|
    \leq |f(x)|+|g(x)|\,|\xi|^{p-1}
\end{align}
for almost every $(x,\xi)\in\Omega\times\mathbb{R}$, where
$f/w,g/w\in L^q_{\mathrm{loc}}(\Omega,w)$ and
\begin{align}\label{conditiong}
    \sup_{B_r\Subset\Omega}r^{sp}
    \left(\fint_{B_r}
    \left(\frac{|g|}{w}\right)^q w\,dx\right)^{\frac{1}{q}}
    \leq M<\infty
\end{align}
for some $M>0$ and $q>\kappa'$, with $\kappa$ to be introduced in \eqref{exponent}. The operator $(-\Delta_{p,w})^s$ is called the weighted fractional $p$-Laplace operator and is defined by
\begin{align*}
    (-\Delta_{p,w})^su(x)
    :=\operatorname{P.V.}\int_{\mathbb{R}^n}
    \frac{|u(x)-u(y)|^{p-2}(u(x)-u(y))}
    {|x-y|^{sp}}K(x,y)\,dy,
\end{align*}
where $\operatorname{P.V.}$ denotes the principal value and the kernel
$K:\mathbb{R}^n\times\mathbb{R}^n\to\mathbb{R}$ is a symmetric measurable function that satisfies
\begin{align}\label{kernal}
    \lambda\frac{w(x)w(y)}{w(B_{x,y})}
    \leq K(x,y)\leq
    \Lambda\frac{w(x)w(y)}{w(B_{x,y})},
\end{align}
for almost every $x,y\in\mathbb{R}^n$, where $\lambda,\Lambda>0$ are constants, and
\[
    B_{x,y}
    :=B_{\frac{|x-y|}{2}}
    \left(\frac{x+y}{2}\right),
    \qquad
    w(B_{x,y}):=\int_{B_{x,y}}w(z)\,dz.
\]

In the purely local case, a substantial body of literature is available concerning regularity theory for various classes of $p$-Laplace equations. To this end, we consider the weighted $p$-Laplace equation
\begin{equation}\label{plap}
    \Delta_{p,w}u=0,
\end{equation}
where
$
    \Delta_{p,w}u
    :=\operatorname{div}
    \big(w(x)|\nabla u|^{p-2}\nabla u\big)
$
is the weighted $p$-Laplace operator. In the unweighted case $w\equiv 1$, the regularity theory is well established; see, for instance, \cite{Dibe1, PLin1,  Moser, PTolks, Uhl} and the references therein. In the weighted setting, authors in \cite{Fabes82} initiated the study for $p=2$ under the assumption $w\in A_2$. These results were subsequently extended to the general nonlinear nonhomogeneous case; see \cite{Heinonen, E.W., Wu} and the references therein. More recently, regularity questions for double-phase problems involving Muckenhoupt weights have also attracted considerable attention; see \cite{Deining26, Tran1, Tran2}. Furthermore, in a mixed local and nonlocal weighted setting, regularity results have been established in \cite{BG26}. 

In the purely nonlocal case, unweighted equations have a vast literature on regularity. For the fractional Laplace equation
$$
    (-\Delta)^su=0,\quad 0<s<1,
$$
Harnack inequality for globally nonnegative solutions goes back to \cite{Landkof}. Subsequently, Kassmann \cite{Kas07} proved classical Harnack inequality fails for sign-changing soltuions of nonlocal equations and further in \cite{Kassmann11} established a Harnack inequality for sign-changing solutions, incorporating a suitable nonlocal tail term. These results were further extended to the nonlinear fractional $p$-Laplace equation
$$
    (-\Delta_p)^su=0,\quad 0<s<1<p<\infty,
$$
in \cite{DKPhar, DKPahp}. Moreover, various aspects of regularity for fractional $p$-Laplace equations have been investigated, including higher regularity \cite{BFL1, BFL2, BFL3, Lind2, Lind1, Chakeretal, GLma, Nowak1, Nowak2, Nowak3}, Lipschitz regularity \cite{BiswasLip}, and $C^{1,\alpha}$-regularity \cite{Silvestre}, respectively. 
In contrast, the regularity theory for the purely nonlocal weighted equations is very limited and to the best of our knowledge the only known work in this direction is \cite{Ok24}, where the authors proved local boundedness, local H\"older continuity and Harnack-type inequalities for equation \eqref{ME} in the homogeneous case $\mathcal{F}\equiv 0$. Our main motive in this article is to address the nonhomogeneous case.

We mainly adopt the De-Giorgi approach motivated by \cite{Ok24} to deal with the nonlocal weighted nature and \cite{BG26} to treat the nonhomogeneity $\mathcal{F}$. One of the key ingredients in this approach is suitable energy estimates in combination with Sobolev-type inequalities. However, we face several difficulties due to the simultaneous presence of nonlocal nature combined with the weight $w$, which may exhibit degeneracy or singularity, and the nonhomogeneity $\mathcal{F}$, which depends on the two parameters $x$ and $u$.

First, the nonlocal character of the operator introduces interactions between the values of the solution inside and outside the domain under consideration, making the control of nonlocal tail contributions indispensable.

Secondly, the weighted measure is not uniformly comparable with the Lebesgue measure, which prevents the direct application of the standard unweighted Sobolev and Poincar\'e inequalities. A further difficulty arises from the nonhomogeneity $\mathcal{F}$. In particular, the term $g(x)|u|^{p-1}$ has the same natural growth order as the principal nonlinear operator and therefore cannot be treated as a simple bounded perturbation. Its contribution must be controlled and suitably absorbed into the principal energy estimates. The scale-invariant integrability assumption \eqref{conditiong}, together with $q>\kappa'$, is crucial in obtaining this control and ensuring that the lower-order contribution does not obstruct the regularity estimates. Moreover, the presence of the nonhomogeneous term $f$ requires additional integrability estimates in the iteration procedures, while the solution-dependent term involving $g$ necessitates a careful choice of exponents to guarantee the absorption of the corresponding energy contributions.

By combining these estimates along with the weighted Sobolev-type inequalities from \cite{Ok24} with suitable iteration arguments, we establish local boundedness and oscillation estimates, which subsequently produce Harnack inequalities and local H\"older continuity. Furthermore, following the approach introduced in \cite{Liao}, we obtain the desired semicontinuity properties.

We emphasize that the present work not only extends the regularity theory developed in \cite{Ok24} to the nonhomogeneous setting but also establishes new results even in the homogeneous case $\mathcal{F}\equiv 0$. In particular, the weak Harnack inequality (Theorem \ref{WHI}) and the semicontinuity results (Theorem \ref{lowersemi} and Corollary \ref{upper}) are new even for homogeneous analogous to \eqref{ME}. Thus, our results provide further developments in the regularity theory of purely nonlocal quasilinear equations with Muckenhoupt weights.

This article is organized as follows: In Section 2, we discuss the functional setting and state some known results. In Section 3, we establish some preliminary results and finally in Section 4, we prove our main results.

\subsection{Main results}
In this subsection, we state our main results. First, we have the local boundedness result for weak subsolutions.
\begin{Theorem}[Local boundedness]\label{localbdd} 
Suppose that $0<s<1<p<\infty$ and $w\in A_p$. Let $u\in W^{s,p}_{\mathrm{loc}}(\Omega,w)\cap L^{p-1}_{sp}(\R^n,w)$ be a weak subsolution of equation (\ref{ME}). Then, there exists a positive constant $C=C(n,p,q,s,M,\lambda, \Lambda,[w]_p)$ such that
\begin{align}
    \sup_{B_\frac{r}{2}(x_0)}u\leq &C\delta^{-\frac{p-1}{p}\frac{\kappa q'}{\kappa-q'}}\Big(\fint_{B_r(x_0)}u_+^pw\;dx\Big)^\frac{1}{p}+\delta \mathrm{Tail}\Big(u_+;x_0,\frac{r}{2}\Big)\nonumber\\
    &+r^{sp'}\Big(\fint_{B_r(x_0)}\Big(\frac{|f|}{w}\Big)^qw\;dx\Big)^\frac{1}{q(p-1)}
\end{align}
whenever $B_r(x_0)\Subset\Omega$ and $\delta\in(0,1]$. Here, $M,\,\kappa$, and $\Tail$ are given by \eqref{conditiong}, \eqref{exponent}, and \eqref{tail}, respectively.  
\end{Theorem}

Next, we state the local H\"older continuity of weak solutions.
\begin{Theorem}[Local H\"{o}lder continuity]\label{HC}
    Suppose that $0<s<1<p<\infty$ and $w\in A_p$. Let $u\in W^{s,p}_{\mathrm{loc}}(\Omega,w)\cap L^{p-1}_{sp}(\R^n,w)$ be a weak solution of equation (\ref{ME}), with $\mathcal{F}$ satisfying (\ref{F}) such that ${f}/{w}\in L^q_{\mathrm{loc}}(\Omega,w)$ with $q>\frac{n}{s}$ and $g\equiv 0$. Then $u$ is locally H\"{o}lder continuous in $\Omega$. Furthermore, there exist constants $C>0$ and $\alpha\in (0,1)$, depending on $n,p,q,s,\lambda, \Lambda,$ and $[w]_p$, such that  
    \begin{align}\label{Holder}
    \mathrm{osc}_{B_\rho(x_0)}\;u:=\sup_{B_\rho(x_0)} u-\inf_{B_\rho(x_0)}\;u\leq C\Big(\frac{\rho}{r}\Big)^\alpha&\Big\{\mathrm{Tail}\Big(u;x_0,\frac{r}{2}\Big)+\Big(\fint_{B_{r}(x_0)}|u|^pw\;dx\Big)^\frac{1}{p}+\nonumber\\
    &r^{sp'}\Big(\fint_{B_{r}(x_0)}\Big(\frac{|f|}{w}\Big)^qw\;dx\Big)^\frac{1}{q(p-1)}\Big\},
    \end{align}
    for every $B_{r}(x_0)\Subset\Omega$ and $\rho\in (0,\frac{r}{2}]$.
\end{Theorem}

Next, we have the Harnack inequality for weak solutions.
\begin{Theorem}[Harnack Inequality]\label{HI}
    Suppose that $0<s<1<p<\infty$ and $w\in A_p$. Let $u\in W^{s,p}_{\mathrm{loc}}(\Omega,w)\cap L^{p-1}_{sp}(\R^n,w)$ be a weak solution of \eqref{ME} such that $u\geq 0$ in $B_R(x_0)\Subset\Omega$. Assume that $\mathcal{F}$ satisfies (\ref{F}) such that ${f}/{w},\;{g}/{w} \in L^q_{\mathrm{loc}}(\Omega,w)$ with $q>\frac{n}{s}$ and $g$ satisfies \eqref{conditiong}. Then there exists $C=C(n,p,q,s,\lambda, \Lambda,M,[w]_p)>0$ such that 
    \begin{align}
        \sup_{B_\frac{r}{2}(x_0)} u\leq C\Big\{\inf_{B_r(x_0)} u+\Big(\frac{r}{R}\Big)^{sp'}\Tail\Big(u_-;x_0,R\Big)+r^{sp'}\Big(\fint_{B_{8r}(x_0)}\Big(\frac{|f|}{w}\Big)^q~w\;dx\Big)^\frac{1}{q(p-1)}\Big\},
    \end{align}
    for every $r\in(0,\frac{R}{16})$.
\end{Theorem}
Now, we state the weak Harnack inequality for supersolutions.
\begin{Theorem} [Weak Harnack Inequality]\label{WHI}
Suppose that $0<s<1<p<\infty$ and $w\in A_p$. Let $u\in W^{s,p}_{\mathrm{loc}}(\Omega,w)\cap L^{p-1}_{sp}(\R^n,w)$ be a weak supersolution of \eqref{ME} such that $u\geq 0$ in $B_R(x_0)\Subset\Omega$. Assume that $\mathcal{F}$ satisfies \eqref{F} such that ${f}/{w},\; {g}/{w} \in L^q_{\mathrm{loc}}(\Omega,w)$ with $q>\frac{n}{s}$ and $g$ satisfies \eqref{conditiong}. Then for every $0<l<\kappa(p-1)$, there exists a constant $C>0$, depending on $n,p,q,s,l,\lambda, \Lambda,M$ and $[w]_p$, such that
\begin{align}\label{FWH}
    \Big(\fint_{B_\frac{r}{2}(x_0)}u^{l}w\;dx\Big)^\frac{1}{l}\leq C\Big\{\inf_{B_\frac{r}{2}(x_0)}u+\Big(\frac{r}{R}\Big)^{sp'}\Tail\Big(u_-;x_0,R\Big)+r^{sp'}\Big(\fint_{B_{8r}(x_0)}\Big(\frac{|f|}{w}\Big)^qw\;dx\Big)^\frac{1}{q(p-1)}\Big\},
\end{align}
for every $r\in(0,\frac{R}{16})$. Here, $\kappa$ is given in \eqref{exponent}.
\end{Theorem}
Finally, we have the following lower semicontinuity result.
\begin{Theorem}[Lower semicontinuity]\label{lowersemi}
Suppose that $0<s<1<p<\infty$ and $w\in A_p$. Let $u\in W^{s,p}_{\mathrm{loc}}(\Omega,w)\cap L^{p-1}_{sp}(\R^n,w)$ be a weak supersolution of \eqref{ME}, which is bounded below in $\R^n$.
    Assume that $\mathcal{F}$ satisfies \eqref{F} such that ${f}/{w},\; {g}/{w} \in L^q_{\mathrm{loc}}(\Omega,w)$ with $q>\kappa'$ and both $f, g$ satisfy condition \eqref{conditiong}. Then $u$ is lower semicontinuous in $\Omega$. Here, $\kappa$ is given in (\ref{exponent}).
\end{Theorem}
As a corollary of Theorem \ref{lowersemi}, we have the following upper semicontinuity result.
\begin{Corollary}[Upper semicontinuity]\label{upper}
Suppose that $0<s<1<p<\infty$ and $w\in A_p$. Let $u\in W^{s,p}_{\mathrm{loc}}(\Omega,w)\cap L^{p-1}_{sp}(\R^n,w)$ be a weak subsolution of \eqref{ME}, which is bounded above in $\R^n$.
    Assume that $\mathcal{F}$ satisfies \eqref{F} such that ${f}/{w},\;{g}/{w} \in L^q_{\mathrm{loc}}(\Omega,w)$ with $q>\kappa'$ and both $f, g$ satisfy condition \eqref{conditiong}. Then $u$ is upper semicontinuous in $\Omega$. Here, $\kappa$ is given in (\ref{exponent}).
\end{Corollary}

\subsection*{Notation and assumptions:} Throughout the rest of the paper, we use the following notation and assumptions, unless otherwise mentioned.
\begin{itemize}

\item $\Omega$ will denote a bounded domain in $\mathbb{R}^n$ with $n\geq 2$.

\item The weight $w\in A_p$, where $0<s<1<p<\infty$.

\item The weak solution/subsolution/supersolution space of \eqref{ME} will be $W^{s,p}_{\mathrm{loc}}(\Omega,w)\cap L^{p-1}_{sp}(\R^n,w)$.

\item For a given subset $\omega$ of an open set $\mathcal{O}$ in $\mathbb{R}^n$, we write $\omega\Subset\mathcal{O}$, if $\omega$ is compactly contained in $\mathcal{O}$.

\item Recall $\kappa=\frac{n}{n-1}+\Tilde{\eta}$ as given in \eqref{exponent}.

\item $M>0$ will denote the constant in the condition \eqref{conditiong}.

\item For a given measurable subset $S$ of $\mathbb{R}^n$ and given functions $f,g$ and $h$ on $S$, we write $f\leq g\leq h$ on $S$ to mean $f\leq g\leq h$ almost everywhere in $S$.

    \item We say $A\backsimeq B$, if there exist hidden constants $c_1,c_2$ both positive such that $$c_1B\leq A \leq c_2 B.$$

    \item The conjugate H\"{o}lder exponent of $l>1$ is denoted by $l'$ and defined by $l':=\frac{l}{l-1}$.

    \item For a measurable subset $E \subset\R ^ n$, $|E|$ denotes the Lebesgue measure of $E$. Moreover, we denote $w(E):=\int_E w(x)\;dx.$ Further, $\overline{E}$ denotes the closure of $E$.
    
   \item By $\sup$ and $\inf$, we mean essential supremum and essential infimum, respectively.

    \item For $r>0$ and $x_0\in\mathbb{R}^n$, we denote $B_r(x_0):=\{x\in\mathbb{R}^n:|x-x_0|<r\}$.

    \item We also recall the notation $B_{x,y}:=B_\frac{|x-y|}{2}(\frac{x+y}{2})$.

    \item For a measurable function $f:E\to \R$, defined on a measurable subset $E\subset\mathbb{R}^n$, we define
    $$f_E:=\fint_E fw\;dx=\frac{1}{w(E)}\int_E f w\;dx.$$

    \item For $k\in\mathbb{R}$, we denote by $k_{\pm}:=\max\{\pm k,0\}$.

    \item By $c$ or $C$, we mean a generic constant, whose values may change from line to line or even on the same line. If a constant $C$ depends on the parameters $l_1,\ldots,l_m$, then we write $C=C(l_1,\ldots,l_m)$.
    
\end{itemize}

\section{Functional setting}
A function $w\in L^1_{\mathrm{loc}}(\R^n)$ with $w>0$ almost everywhere in $\mathbb{R}^n$ is called a weight. For $\Omega \subset \R ^ n$ and $1<p<\infty$, the weighted space $L ^ p(\Omega,w)$ is defined as
$$L ^ p(\Omega,w):=\Big\{u:\R^n\to \R \mbox{ measurable function } :\int_\Omega |u|^pw\;dx<\infty\Big\},$$ 
which is a Banach space equipped with norm
$$\|u\|_{L^p(\Omega,w)}=\Big(\int_\Omega |u|^pw\;dx\Big)^\frac{1}{p}.$$
A function $u$ is said to be in $L^p_{\mathrm{loc}}(\Omega,w)$ if $u\in L^p(\Omega',w)$ for every $\Omega'\Subset\Omega$. For $1<p<\infty$, the Muckenhoupt class $A_p$ is defined as the collection of all weights $w$ on $\R^n$ such that 
    $$[w]_p:=\sup_{B\subset\R^n}\Big(\frac{1}{|B|}\int_B w\;dx\Big)\Big(\frac{1}{|B|}\int_Bw^\frac{1}{1-p}\;dx\Big)^{p-1}<\infty.$$
If $-n<\alpha<(p-1)n$, then the function $x\to|x|^\alpha$ belongs to the Muckenhoupt class $A_p$. The Muckenhoupt weights enjoy the doubling property; that is, if $w\in A_p$, then there exists a doubling constant $c_w=c_w(n,p,[w]_p)>0$ such that 
\begin{align}\label{doubling}
    w(2B)\leq c_ww(B),\quad\mbox{for all balls } B\subset \R^n.
\end{align}
Furthermore, for every measurable subset $D$ of a ball $B\subset \R^ n$, we have 
\begin{align}\label{comparingmeasure}
    \frac{1}{[w]_p}\Big(\frac{|D|}{|B|}\Big)^p\leq \frac{w(D)}{w(B)}\leq c\Big(\frac{|D|}{|B|}\Big)^\sigma
\end{align}
for some positive constants $c,\sigma$, depending only on $n,\,p$, and $[w]_p$. The following lemma will be useful for our argument.
\begin{Lemma}(\cite[Lemma 2.4]{Ok24})\label{intlem}
Let $1<p<\infty$ and $w\in A_p$. Then for $B_r(x_0)\subset \R^ n$ and $0<t\leq t_0$, the following hold:
\begin{itemize}
    \item [(i)] $\int_{B_r(x_0)}|x-x_0|^t\frac{w(x)}{w(B_{x,x_0})}\;dx~\backsimeq\frac{r^t}{t}$,

    \item [(ii)] $\int_{\R^n\setminus B_r(x_0)}\frac{1}{|x-x_0|^t}\frac{w(x)}{w(B_{x,x_0})}\;dx~\backsimeq\frac{r^t}{t}$,
\end{itemize}
where the constants depend only on $n,\;p,\;t_0$, and $[w]_p$.
\end{Lemma}
For $0<s<1<p<\infty$ and $w\in A_p$, the fractional weighted Sobolev space $W^{s,p}(\Omega,w)$ is defined by
$$W^{s,p}(\Omega,w):=\{u\in L^p(\Omega,w): [u]_{w,p,\Omega}<\infty\},$$ where 
\begin{align}
    [u]_{w,p,\Omega}:=\int_{\Omega}\int_{\Omega}\Big(\frac{|u(x)-u(y)|^p}{|x-y|^{sp}}\Big)\frac{w(x)w(y)}{w(B_{x,y})}\;dx\;dy.
\end{align}
The space $W^{s,p}(\Omega,w)$ forms a Banach space
under the norm
$$\|u\|_{W^{s,p}(\Omega,w)}:=\Big(\|u\|_{L^{p}(\Omega,w)}^p+[u]_{w,p,\Omega}^p\Big)^\frac{1}{p}.$$ We define the space
$$
W^{s,p}_{0}(\Omega,w):=\{u\in W^{s,p}(\mathbb{R}^n,w):u=0\text{ in }\mathbb{R}^n\setminus\Omega\}.
$$
The space $W^{s,p}_{\mathrm{loc}}(\Omega,w)$ can be defined by the standard way. 

We define the tail space $L ^ {p-1} _{sp}(\R^n,w)$ by
$$L ^ {p-1} _{sp}(\R^n,w):=\Big\{u\in L^{p-1}_{\mathrm{loc}}(\R^n,w):\int_{\R^n}\frac{|u(x)|^{p-1}}{(1+|x|^{sp})}\frac{w(x)dx}{w(B_{x,0})}<\infty\Big\}.$$
For $u\in L ^ {p-1} _{sp}(\R^n,w)$, the tail of $u$ with respect to the ball $B_r(x_0)$ is denoted by $\mathrm{Tail}(u;x_0,r)$ and defined as
\begin{align}\label{tail}
    \mathrm{Tail}(u;x_0,r)=\Big(r^{sp}\int_{\R^n\setminus B_r(x_0)}\frac{|u(x)|^{p-1}}{|x-x_0|^{sp}}\frac{w(x)dx}{w(B_{x,x_0})}\Big)^\frac{1}{p-1}.
\end{align}
\begin{Remark}\label{tailf}
    If $u\in L ^ {p-1} _ {sp}(\R^n,w)$ and $B_r(x_0)\subset\R^n$ is a ball with $r>0$, then $\Tail(u;x_0,r)<\infty.$
\end{Remark}

\begin{Lemma}\label{lemmatail}
    If $u\in W^{s,p}_{\mathrm{loc}}(\Omega,w) \cap L ^ {p-1}_{sp}(\R^n,w)$ and $\varphi\in W^{s,p}_{0}(\Omega',w)$ for some $\Omega'\Subset\Omega$, then
    $$\int_{\R^n}\int_{\R^n}\frac{|u(x)-u(y)|^{p-2}(u(x)-u(y))(\varphi(x)-\varphi(y))}{|x-y|^{sp}}K(x,y)\;dx\;dy<\infty.$$
\end{Lemma}
\begin{proof}
Let $\Omega'\Subset\Omega''\Subset\Omega$ with $4r=\mathrm{dist}(\partial\Omega',\partial\Omega'')$. Due to the compactness of $\overline{\Omega'}$, there exists $x_1,x_2,...,x_N\in\Omega'$ such that $$\Omega'\subset \cup_{1\leq i\leq N}B_r(x_i).$$ Now, we have
\begin{align}
    &\Big|\int_{\R^n}\int_{\R^n}\frac{|u(x)-u(y)|^{p-2}(u(x)-u(y))(\varphi(x)-\varphi(y))}{|x-y|^{sp}}K(x,y)\;dx\;dy\Big|\nonumber\\
    &\leq \Lambda\int_{\R^n}\int_{\R^n}\frac{|u(x)-u(y)|^{p-1}|\varphi(x)-\varphi(y)|}{|x-y|^{sp}}\frac{
    w(x)w(y)}{w(B_{x,y})}\;dx\;dy\nonumber\\
    &:=I_1+2I_2,
\end{align}
where $$I_1:=\Lambda\int_{\Omega''}\int_{\Omega''}\frac{|u(x)-u(y)|^{p-1}|\varphi(x)-\varphi(y)|}{|x-y|^{sp}}\frac{
    w(x)w(y)}{w(B_{x,y})}\;dx\;dy,$$
$$I_2:=\Lambda\int_{\R^n\setminus\Omega''}\int_{\Omega''}\frac{|u(x)-u(y)|^{p-1}|\varphi(x)-\varphi(y)|}{|x-y|^{sp}}\frac{
    w(x)w(y)}{w(B_{x,y})}\;dx\;dy.$$
    
\textbf{Estimate of $I_1$:} Since $u,\;\varphi\in W^{s,p}(\Omega'',w)$, using H\"{o}lder's inequality, we deduce
\begin{align}
   I_1&\leq \Big(\int_{\Omega''}\int_{\Omega''}\frac{|u(x)-u(y)|^p}{|x-y|^{sp}}\frac{
    w(x)w(y)}{w(B_{x,y})}\;dx\;dy\Big)^\frac{1}{p'}\Big(\int_{\Omega''}\int_{\Omega''}\frac{|\varphi(x)-\varphi(y)|^p}{|x-y|^{sp}}\frac{
    w(x)w(y)}{w(B_{x,y})}\;dx\;dy\Big)^\frac{1}{p}\nonumber<\infty.
\end{align}
\textbf{Estimate of $I_2$:} We have
\begin{align}\label{B}
    I_2&=\Lambda\int_{\R^n\setminus\Omega''}\int_{\Omega''}\frac{|u(x)-u(y)|^{p-1}|\varphi(x)|}{|x-y|^{sp}}\frac{
    w(x)w(y)}{w(B_{x,y})}\;dx\;dy\nonumber\\
    &=\Lambda\int_{\R^n\setminus\Omega''}\int_{\Omega'}\frac{|u(x)-u(y)|^{p-1}|\varphi(x)|}{|x-y|^{sp}}\frac{
    w(x)w(y)}{w(B_{x,y})}\;dx\;dy\nonumber\\
    &\leq \Lambda \int_{\Omega'}\int_{\R^n\setminus \Omega''}\frac{|u(x)-u(y)|^{p-1}|\varphi(x)|}{|x-y|^{sp}}\frac{
    w(x)w(y)}{w(B_{x,y})}\;dy\;dx\nonumber\\
    &\leq 2^{p-2}\Lambda \Big(\int_{\Omega'}\int_{\R^n\setminus \Omega''}\frac{|u(x)|^{p-1}|\varphi(x)|}{|x-y|^{sp}}\frac{
    w(x)w(y)}{w(B_{x,y})}\;dy\;dx\nonumber\\
    &+\int_{\Omega'}\int_{\R^n\setminus \Omega''}\frac{|u(y)|^{p-1}|\varphi(x)|}{|x-y|^{sp}}\frac{
    w(x)w(y)}{w(B_{x,y})}\;dy\;dx\Big)\nonumber\\
    &\leq 2^{p-2}\Lambda \Big(\int_{\Omega'}|u(x)|^{p-1}|\varphi(x)|\Big(\int_{\R^n\setminus B_r(x)}\frac{1}{|x-y|^{sp}}\frac{
    w(y)}{w(B_{x,y})}\;dy\Big)w(x)\;dx\nonumber\\
    &+\sum_{i=1}^N \int_{B_r(x_i)}\Big(\int_{\R^n\setminus B_{2r}(x_i)}\frac{|u(y)|^{p-1}}{|x-y|^{sp}}\frac{
    w(y)}{w(B_{x,y})}\;dy\Big)|\varphi(x)|w(x)\;dx\Big).
\end{align}
For $x\in B_r(x_i),\;y\in \R^n\setminus {B_{2r}(x_i)}$, we have $B_{x,y} \cup B_{x_i,y}\subset B_{2|x_i-y|}(x_i)$. Thus, using \eqref{comparingmeasure}, we get
\begin{align}\label{B0}
    \frac{w(B_{x_i,y})}{w(B_{x,y})}= \frac{w(B_{x_i,y})}{w(B_{2|x_i-y|}(x_i))} \frac{w(B_{2|x_i-y|}(x_i))}{w(B_{x,y})}&\leq C(p,[w]_p)\Big(\frac{|B_{x_i,y}|}{|B_{2|x_i-y|}(x_i)|}\Big)^\sigma\Big(\frac{|B_{2|x_i-y|}(x_i)|}{|B_{x,y}|}\Big)^p\nonumber\\
    &\leq C\Big(\frac{|x_i-y|}{|x-y|}\Big)^{np}\nonumber\\
    &\leq C\Big(1+\frac{|x_i-x|}{|x-y|}\Big)^{np}\leq C,
\end{align}
for some $C>0$, depending on $n,\;p$, and $[w]_p$. Applying Lemma \ref{intlem}, Remark \ref{tailf} and (\ref{B0}), estimate (\ref{B}) yields 
\begin{align*}
    I_2&\leq C\Big(r^{-sp}\int_{\Omega'}|u(x)|^{p-1}|\varphi(x)|w(x)\;dx\nonumber\\
    &+\sum_{i=1}^N \int_{B_r(x_i)}\Big(\int_{\R^n\setminus B_{2r}(x_i)}\frac{|u(y)|^{p-1}}{|x_i-y|^{sp}}\frac{
    w(y)}{w(B_{x_i,y})}\;dy\Big)|\varphi(x)|w(x)\;dx\Big)\nonumber\\
    &\leq C\Big(r^{-sp}\int_{\Omega'}|u(x)|^{p-1}|\varphi(x)|w(x)\;dx\nonumber\\
    &+\sum_{i=1}^N r^{-sp}\Tail^{p-1}(u;x_i,2r)\int_{B_r(x_i)}|\varphi(x)|w(x)\;dx\Big)\nonumber\\
    &\leq Cr^{-sp}\Big(\int_{\Omega'}|u(x)|^{p-1}|\varphi(x)|w(x)\;dx\nonumber\\
    &+\Big(\int_{\Omega''}|\varphi(x)|w(x)\;dx\Big)\sum_{i=1}^N \Tail^{p-1}(u;x_i,2r)\Big)\nonumber\\
    &\leq Cr^{-sp}\Big(\|\phi\|_{L^p(\Omega',w)}\|u\|_{L^p(\Omega',w)}^{p-1}
    +\|\varphi\|_{L^1(\Omega'',w)}\sum_{i=1}^N \Tail^{p-1}(u;x_i,2r)\Big)<\infty.
\end{align*}
This completses the proof.
\end{proof}
We are now ready to define the notion of weak solutions of \eqref{ME}.
\begin{Definition}\label{def}
    A function $u\in W^{s,p}_{\mathrm{loc}}(\Omega,w) \cap L^{p-1}_{sp}(\R^n,w)$ is said to be a weak subsolution (or supersolution) to equation \eqref{ME} if for every $\Omega'\Subset\Omega$ and for every nonnegative $\varphi \in W^{s,p}_{0}(\Omega',w)$, the following holds:
    \begin{equation}\label{defeqn}
    \begin{split}
        &\int_{\R^n}\int_{\R^n}\frac{|u(x)-u(y)|^{p-2}(u(x)-u(y))(\varphi(x)-\varphi(y))}{|x-y|^{sp}} K(x,y)\;dx\;dy\leq(\mbox{ or } \geq) \int_\Omega \mathcal{F}(x,u)\varphi\;dx.
        \end{split}
    \end{equation}
    A function $u\in W^{s,p}_{\mathrm{loc}}(\Omega,w) \cap L^{p-1}_{sp}(\R^n,w)$ is said to be a solution to \eqref{ME} if it is both a weak subsolution and a weak supersolution of (\ref{ME}).
\end{Definition}
\begin{Remark}
 By Lemma \ref{lemmatail}, Definition \ref{def} is well stated.
\end{Remark}
\begin{Lemma}\label{Subsolution}
If $u$ is a weak subsolution of (\ref{ME}), then $u_+$ is a weak subsolution of 
    \begin{align}\label{SS}
     (-\De_{p,w})^su-|g(x)|~|u|^{p-1}=|f|\text{ in }\Omega.
\end{align}
\end{Lemma}
\begin{proof}
     Suppose $\Omega'\Subset\Omega$ and $\psi\in W^{1,p}_{0}(\Omega',w)$ is a nonnegative function. For each $m\in\mathbb{N}$, consider the function $u_m(x):=\min\{m\,u_+(x),1\}$, which converges to $\chi_{\mathrm{supp}(u_+)}$ pointwise almost everywhere in $\Omega$.  Since $u$ is a weak subsolution of \eqref{ME}, incorporating $\varphi=\psi\,u_m$ as a test function in \eqref{defeqn}, we get
\begin{align}\label{S11}
    I_1\leq I_2,
\end{align}
where
$$I_1:=\int_{\R^n}\int_{\R^n}\frac{|u(x)-u(y)|^{p-2}(u(x)-u(y))(u_m(x)\psi(x)-u_m(y)\psi(y))}{|x-y|^{sp}} K(x,y)\;dx\;dy,$$
and $$I_2:=\int_{\Omega'}\mathcal{F}(x,u)\psi\,u_m\;dx.$$
Using the hypothesis \eqref{F}, one has $I_2\leq I_{21}+I_{22}$ with
$$I_{21}:=\int_{\Omega'} |g|~|u|^{p-1} u_m\psi \;dx\quad\mbox{ and } \quad I_{22}:=\int_{\Omega'} |f|~u_m\psi\;dx.$$
Now following the lines of proof of \cite[estimates (2.11)-(2.12), page 5398]{GK22} and using the Lebesgue's dominated convergence theorem, we deduce that 
\begin{align}\label{S12}
    \lim_{m\to\infty}I_2\geq \int_{\R^n}\int_{\R^n}\frac{|u_+(x)-u_+(y)|^{p-2}(u_+(x)-u_+(y))(\psi(x)-\psi(y))}{|x-y|^{sp}} K(x,y)\;dx\;dy.
\end{align}
Since $q>\kappa'$, we obtain that $g|u|^{p-1}\psi\in L^1(\Omega')$ and hence by the Lebesgue's dominated convergence theorem, we get 
\begin{align}
    \int_{\Omega'} |g|~|u|^{p-1} u_m\psi \;dx\to \int_{\Omega'} |g|~|u_+|^{p-1}\psi \;dx \text{ as } m\to\infty.
\end{align}
We observe that
\begin{align}\label{S13}
    \int_{\Omega'} |f|u_m\psi\;dx\leq  \int_{\Omega'} |f|\psi\;dx\text{ for all }m\in\mathbb{N}.
\end{align}
Taking $m\to\infty$ in both sides of (\ref{S11}) and utilizing (\ref{S12})-(\ref{S13}), we deduce that
\begin{align*}
  \int_{\R^n}\int_{\R^n}&\frac{|u_+(x)-u_+(y)|^{p-2}(u_+(x)-u_+(y))(\varphi(x)-\varphi(y))}{|x-y|^{sp}} K(x,y)\;dx\;dy\nonumber\\
  &-\int_{\Omega'} g|u_+|^{p-1}\varphi \;dx\leq \int_{\Omega'}|f|\varphi\;dx. 
\end{align*}
Consequently, $u_+$ is a weak subsolution of (\ref{SS}).
\end{proof}
\subsection{Known results}
Taking into account \cite[Theorem 2.19 and Remark 2.20]{Ok24}, we have the following result.
\begin{Theorem}[Weighted Sobolev-Poincar\'{e} Inequality]\label{SPI}
  Let $B_R=B_R(x_0)\subset\R^n$ be a ball with $n\geq 2$. Assume that $0<s<1<p<\infty$ and $w\in A_p$. There exists positive constants $c$ and $\Tilde{\eta}$, depending on $n,p$ and $[w]_p$, such that, for all $u\in W^{s,p}(B_R)$ and for every $1\leq k\leq \frac{n}{n-s}+\Tilde{\eta}$,
    $$\Big(\fint_{B_R}|u-u_{B_R}|^{kp}w\;dx\Big)^\frac{1}{kp}\leq cR^s\Big(\fint_{B_R}\int_{B_R}\frac{|u(x)-u(y)|^p}{|x-y|^{sp}}\frac{w(x)w(y)}{w(B_{x,y})}\;dx\;dy\Big)^\frac{1}{p},$$
    where $u_{B_R}:=\frac{1}{w(B_R)}\int_{B_R}uw\;dx$.
\end{Theorem}

\begin{Remark}
We denote 
    \begin{align}\label{exponent}
        \kappa=\frac{n}{n-s}+\Tilde{\eta},
    \end{align}
    where $\Tilde{\eta}$ is found in Theorem \ref{SPI}.
\end{Remark}

The following result follows from \cite[Lemma 7.1]{Enrico}.
\begin{Lemma}\label{seqconv}
    Let $\{A_j\}_{j=0}^{\infty}$ be a sequence of positive reals such that $$A_{j+1}\leq ab^jA_j^{1+\beta},$$ for some $a>0,\;\beta>0$ and $b>1$. If $A_0\leq a^{-\frac{1}{\beta}}b^{-\frac{1}{\beta^2}}$, then $A_j\to 0$ as $j\to 0$.
\end{Lemma}

\begin{Lemma}\label{iterativelem}
    Let $h:[t_0, t_1]\to [0,\infty)$ be a function such that for every $t_0\leq t<s\leq t_1$, $$h(t)\leq \theta h(s)+\frac{A}{(s-t)^\tau}+B,$$
    for some $\theta\in (0,1), \tau>0,\;A>0,\;B>0$. Then there exists a constant $C>0$, depending only on $\theta,\;\tau$ such that $$h(t)\leq C\Big(\frac{A}{(s-t)^\tau}+B\Big),$$
    for every $t_0\leq t<s\leq t_1$.
\end{Lemma}
The next result is Krylov-Safonov covering lemma \cite{KSc}, whose proof follows similarly as in \cite[Lemma 7.2]{JN}.
\begin{Lemma}\label{covering}
    Let $w$ be a doubling measure. Let $E\subset B_r(x_0)$ be a $w$-measurable set and $\delta\in(0,1)$. Define $$E_\delta:=\cup_{0<\rho\leq \frac{2r}{3}}\{B_r(x_0)\cap B_{3\rho}(x): x\in B_r(x_0), w(E\cap B_{3\rho}(x))>\delta w(B_\rho(x))\}.$$ Then, either $E_\delta=B_r(x_0)$ or $w(E_\delta)\geq \frac{w(E)}{\delta c_w}$, where $c_w$ is the doubling constant in \eqref{doubling} for $w$.
\end{Lemma}

\section{Preliminary results}
\subsection{Energy Estimate}

\begin{Lemma}[Energy estimate for subsolutions]\label{Energy}
    Suppose $B_r(x_0)\Subset \Omega$ and $\psi\in C^\infty_c(B_r(x_0))$ is a nonnegative function. Then there exists a constant $C=C(p,\lambda,\Lambda)$ such that
\begin{align}\label{E1}
    &\fint_{B_r(x_0)}\int_{B_r(x_0)}\frac{|v_\pm(x)\psi(x)-v_\pm(y)\psi(y)|^p}{|x-y|^{sp}}\frac{w(x)w(y)}{w(B_{x,y})}\;dx\;dy\nonumber\\
    &\leq C\Big\{ \fint_{B_r(x_0)}\int_{B_r(x_0)}\Big(\frac{|\psi(x)-\psi(y)|\max\{v_\pm(x),v_\pm(y)\}}{|x-y|^{s}}\Big)^p\frac{w(x)w(y)}{w(B_{x,y})}\;dx\;dy\nonumber\\
    &+\Big(\fint_{B_r(x_0)}v_\pm\psi^p w\;dx\Big)\sup_{y\in \supp \,\psi}\int_{\R^n\setminus B_r(x_0)}\frac{(v(x))_\pm^{p-1}}{|x-y|^{sp}}\frac{w(x)}{w(B_{x,y})}\;dx\Big\}\nonumber\\
    &+\fint_{B_r(x_0)}|g|~|u|^{p-1}v_\pm\psi^p\;dx+\fint_{B_r(x_0)}|f|~v_\pm\psi^p\;dx,
\end{align}
holds for $v_{+}=(u-k)_{+}$ if $u$ is a weak subsolution and for $v_-=(u-k)_-$ if $u$ is a weak supersolution of \eqref{ME} with any $k\in\R$.
\end{Lemma}
\begin{proof}
    Our proof relies heavily on the proof of \cite[Theorem 1.4]{Kussi16} and \cite[Lemma 3.1]{GK22}. To avoid repetitions, we mainly highlight the changes. If $u$ is a weak subsolution, incorporating $\varphi=v_+\psi^p$ in \eqref{defeqn}, we obtain
    \begin{align}\label{111}
      \underbrace{\int_{\R^n}\int_{\R^n}\frac{|u(x)-u(y)|^{p-2}(u(x)-u(y))(\psi(x)-\psi(y))}{|x-y|^{sp}}K(x,y)\;dx\;dy}_{I_1}\leq \int_{\Omega}\mathcal{F}(x,u)v_+\psi^p\;dx.
    \end{align}
Proceeding along the lines of proof of \cite[estimates (3.2), (3.4)]{Kussi16}, we get
\begin{align}\label{E2}
    I_1&\geq \frac{1}{2}\int_{B_r(x_0)}\int_{B_r(x_0)}\frac{|v_+(x)-v_+(y)|^p\max\{\psi(x),\psi(y)\}^p}{|x-y|^{sp}}K(x,y)\;dx\;dy\nonumber\\
&-C\int_{B_r(x_0)}\int_{B_r(x_0)}\frac{|\psi(x)-\psi(y)|^p\max\{v_+(x),v_+(y)\}^p}{|x-y|^{sp}}K(x,y)\;dx\;dy\nonumber\\
&-{C\Big(\sup_{y\in\mathrm{supp}\,\psi}\int_{\R^n\setminus B_r(x_0)}\frac{|v_+(x)|^{p-1}}{|x-y|^{sp}}\frac{w(x)}{w(B_{x,y})}\;dx\Big)\int_{B_r(x_0)}v_+(y)\psi(y)^p w(y)\;dy},
\end{align}
for some constant $C=C(p,\Lambda)>0$. Using hypothesis \eqref{F}, \eqref{kernal} and  \eqref{E2} in \eqref{111}, we obtain our desired estimate \eqref{E1}.

If $u$ is a weak supersolution of \eqref{ME}, then the result follows by taking into account the fact that, $v=-u$ will be a weak subsolution of 
\begin{equation*}\label{-u}
(-\Delta_{p,w})^s\,v=\mathcal{G}(x,v)\text{ in }\Omega,
\end{equation*}
where $\mathcal{G}(x,v):=-\mathcal{F}(x,-v)$, with $\mathcal{G}$ satisfying \eqref{F}.
\end{proof}

\begin{Lemma}[Energy estimate for supersolutions]\label{EWH}
    Suppose $u$ is a weak supersolution of \eqref{ME} such that $u\geq 0$ in $B_R(x_0)\Subset\Omega$. Let $0<r\leq \frac{3R}{4}$ and $\psi\in C^\infty_c(B_r(x_0))$ be a nonnegative function. For $1<\eta<p$ and $d>0$, there exists a constant $C=C(n,p,\eta,\lambda,\Lambda,[w]_p)>0$ such that
    \begin{align}\label{SR1}
        &\int_{B_r(x_0)}\int_{B_r(x_0)}
\frac{|\psi(x) v(x)-\psi(y)v(y)|^p}{|x-y|^{sp}}
\frac{w(x)w(y)}{w(B_{x,y})}\;dx\;dy\nonumber\\
&\leq C\Big\{
\int_{B_r(x_0)}\int_{B_r(x_0)}
\frac{|\psi(x)-\psi(y)|^p\max\{v(x),v(y)\}^p}{|x-y|^{sp}}
\frac{w(x)w(y)}{w(B_{x,y})}\;dx\;dy\nonumber\\
&+\Big(\sup_{x\in\supp(\psi)}
\int_{\R^n\setminus B_r(x_0)}
\frac{1}{|x-y|^{sp}}
\frac{w(y)}{w(B_{x,y})}\;dy
+d^{1-p}R^{-sp}\Tail^{p-1}(u_-;x_0,R)\Big)\nonumber\\
&\int_{B_r(x_0)}\psi^pv^pw\;dx
+\int_{B_r(x_0)}|g|u^{p-1}\psi^p(u+d)^{1-\eta}\;dx
+\int_{B_r(x_0)}|f|\psi^p(u+d)^{1-\eta}\;dx
\Big\}
    \end{align}
    with $v=(u+d)^\frac{p-\eta}{p}$. Here, $\Tail$ is given in \eqref{tail}.
\end{Lemma}
\begin{proof}
Choosing $\varphi=\psi^p(u+d)^{1-\eta}$ in \eqref{defeqn}, we obtain
    \begin{align}\label{RH1}
       I_{11}+I_{12}\geq \int_{B_r(x_0)}\mathcal{F}(x,u)\varphi\,dx,
    \end{align}
where $$I_{11}:=\int_{B_r(x_0)}\int_{B_r(x_0)}\frac{|u(x)-u(y)|^{p-2}(u(x)-u(y))(\varphi(x)-\varphi(y))}{|x-y|^{sp}}K(x,y)\;dx\;dy$$
    and $$I_{12}:=2\int_{\R^n\setminus B_r(x_0)}\int_{B_r(x_0)}\frac{|u(x)-u(y)|^{p-2}(u(x)-u(y))(\varphi(x)-\varphi(y))}{|x-y|^{sp}}K(x,y)\;dx\;dy$$

    Proceeding as in the proof of \cite[Lemma 5.1, {pages 1830–1833}]{Kussi14}, we obtain
    \begin{align}\label{WW2}
        I_{21}&\leq -{C(p,\eta)}\int_{B_r(x_0)}\int_{B_r(x_0)}\frac{|v(x)-v(y)|^p}{|x-y|^{sp}}\psi(y)^p\,K(x,y)\;dx\;dy\nonumber\\
    &+\frac{{C(p)}}{(\eta-1)^{p-1}}\int_{B_r(x_0)}\int_{B_r(x_0)}\frac{|\psi(x)-\psi(y)|^p}{|x-y|^{sp}}\max\{v(x),v(y)\}^pK(x,y)\;dx\;dy.
    \end{align}

    Moreover, proceeding as in the proof of \cite[Lemma 5.1, {page 1830}]{Kussi14}, we obtain
\begin{align}\label{WW3}
    I_{12}\leq C(p,\Lambda)\Bigg(&\sup_{x\in\supp\,\psi}\int_{\R^n\setminus B_r(x_0)}\frac{1}{|x-y|^{sp}}\frac{w(y)}{w(B_{x,y})}\;dy\nonumber\\
    &+d^{1-p}\int_{\R^n\setminus B_r(x_0)}\frac{{(u(y))_-^{p-1}}}{|x-y|^{sp}}\frac{w(y)}{w(B_{x,y})}\;dy\Bigg)\int_{B_r(x_0)}\psi^pv^pw\;dx.
\end{align}
To obtain the last estimate \eqref{WW3} above, we have also used the hypothesis \eqref{kernal} on $K$. In order to estimate the R.H.S. of (\ref{WW3}), we observe that for $0<r\leq\frac{3R}{4}$ and $y\in \R^n\setminus B_R(x_0)$, one has 
\begin{align}
    \frac{|y-x_0|}{|x-y|}\leq 1+\frac{|x-x_0|}{|x-y|}\leq 1+\frac{r}{R-r}\leq 4.
\end{align}
Furthermore, since $B_{x,y}\cup B_{x_0,y}\subset B_{2|y-x_0|}(x_0)$, using (\ref{comparingmeasure}), we have
\begin{align}
    \frac{w(B_{x_0,y})}{w(B_{x,y})}&=\frac{w(B_{x_0,y})}{w(B_{2|y-x_0|}(x_0))}\frac{w(B_{2|y-x_0|}(x_0))}{w(B_{x,y})}\nonumber\\
    &\leq C\Big(\frac{|B_{x_0,y}|}{|B_{2|y-x_0|}(x_0)|}\Big)^\sigma\Big(\frac{|B_{2|y-x_0|}(x_0)|}{|B_{x,y}|}\Big)^p\leq C\Big(\frac{|y-x_0|}{|x-y|}\Big)^{np}\leq C,
\end{align}
for some constant $C=C(n,p,[w]_p)>0$.
Therefore, we deduce that 
\begin{align}\label{WW4}
   {\int_{\R^n\setminus B_r(x_0)}\frac{(u(y))_-^{p-1}}{|x-y|^{sp}}\frac{w(y)}{w(B_{x,y})}\;dy}&\leq \int_{\R^n\setminus B_R(x_0)}\frac{(u(y))_-^{p-1}}{|x_0-y|^{sp}}\frac{w(y)}{w(B_{x_0,y})}\;dy\nonumber\\
   &=R^{-sp}\Tail^{p-1}(u_-;x_0,R). 
\end{align}
Using \eqref{WW2}, \eqref{WW3}, \eqref{WW4}, and \eqref{F} along with \eqref{kernal}, estimate \eqref{RH1} reveals our desired estimate (\ref{SR1}).
\end{proof}

\begin{Lemma}[Logarithmic estimate for supersolutions]\label{LES}
    Let $u$ be a weak supersolution to \eqref{ME} such that $u\geq 0$ in $B_R(x_0)\Subset \Omega$. Then, there exists a constant $C=C(n,s,p,\lambda,\Lambda,M,[w]_p)>0$ such that 
    \begin{align}\label{logestimate1}
    \fint_{B_r(x_0)}\int_{B_r(x_0)}&\frac{|\log(u(x)+d)-\log(u(y)+d)|^p}{|x-x_0|^{sp}}\frac{w(x)w(y)}{w(B_{x,y})}\;dx\;dy\nonumber\\
    &\leq \frac{C}{r^{sp}}\Big\{1+d^{1-p}\Big(\frac{r}{R}\Big)^{sp}\Tail^{p-1}(u_-;x_0,R)+d^{1-p}r^{sp}\Big(\fint_{B_{2r}(x_0)}\Big(\frac{|f|}{w}\Big)^qw\;dx\Big)^\frac{1}{q}\Big\},
    \end{align}
    for every $0<r<\frac{R}{2}$ and $d>0$. Here, $M$ and $\Tail$ are given in \eqref{conditiong} and \eqref{tail}, respectively.
\end{Lemma}
\begin{proof}
 Let $\psi\in C^\infty_c(B_{\frac{3r}{2}}(x_0))$ be a nonnegative function such that $0\leq \psi \leq 1$ in $B_\frac{3r}{2}(x_0)$, $\psi\equiv1$ in $B_r(x_0)$ and $|\nabla\psi|\leq \frac{4}{r}$. For $d>0$, choosing $\varphi=\psi^p(u+d)^{1-p}$ in \eqref{defeqn}, we obtain
\begin{align}\label{weaksuper}
   \underbrace{\int_{\R^n}\int_{\R^n}\frac{|u(x)-u(y)|^{p-2}(u(x)-u(y))(\varphi(x)-\varphi(y))}{|x-y|^{sp}}K(x,y)\;dx\;dy}_{=I_1}\geq \underbrace{\int_{B_{2r}(x_0)}\mathcal{F}(x,u)\varphi\;dx}_{=I_2}.
\end{align}
Proceeding as in the proof of \cite[Proposition 3.11]{Ok24}, we deduce
\begin{align}\label{Log1}
    I_1&\leq -C\int_{B_r(x_0)}\int_{B_r(x_0)}\frac{|\log(u(x)+d)-\log(u(y)+d)|^p}{|x-y|^{sp}}\frac{w(x)w(y)}{w(B_{x,y})}\;dx\;dy+\frac{C}{r^{sp}}w(B_r(x_0))\nonumber\\
    &+C d^{1-p}w(B_r(x_0))R^{-{sp}}\Tail^{p-1}(u_-;x_0,R),
\end{align}
for some positive constant $C=C(n,p,\lambda,\Lambda,[w]_p)$. Using \eqref{F}, we get 
$$|I_2|\leq I_{21}+I_{22},$$
where
$$I_{21}:=\int_{B_{2r}(x_0)}|g|u^{p-1}\psi^p(u+d)^{1-p}\;dx
$$
and
$$
I_{22}:=\int_{B_{2r}(x_0)}|f|\psi^p(u+d)^{1-p}\;dx.
$$
Applying H\"{o}lder's inequality, one has
\begin{align}
    I_{21}\leq \int_{B_{2r}(x_0)}|g|u^{p-1}\varphi^p(u+d)^{1-p}\;dx&\leq \int_{B_{2r}(x_0)}\frac{|g|}{w}\,w\;dx\leq w(B_{2r}(x_0))\Big(\fint_{B_{2r}(x_0)}\Big(\frac{|g|}{w}\Big)^q\,w\;dx\Big)^\frac{1}{q}\nonumber\\
    &\leq Cw(B_{r}(x_0))\Big(\fint_{B_{2r}(x_0)}\Big(\frac{|g|}{w}\Big)^q\,w\;dx\Big)^\frac{1}{q},
\end{align}
and 
\begin{align}\label{Log2}
    I_{22}=\int_{B_{2r}(x_0)}|f|\psi\;dx&=\int_{B_{2r}(x_0)}|f|\varphi^p(u+d)^{1-p}\;dx\leq d^{1-p}\int_{B_{2r}(x_0)}\Big(\frac{|f|}{w}\Big)w\;dx\nonumber\\
    &\leq d^{1-p}w(B_{2r}(x_0))\Big(\fint_{B_{2r}(x_0)}\Big(\frac{|f|}{w}\Big)^qw\;dx\Big)^\frac{1}{q}\nonumber\\
    &\leq Cd^{1-p}w(B_{r}(x_0))\Big(\fint_{B_{2r}(x_0)}\Big(\frac{|f|}{w}\Big)^qw\;dx\Big)^\frac{1}{q},
\end{align}
for some constant $C=C(n,[w]_p)>0$. Substituting estimates \eqref{Log1}-\eqref{Log2} into \eqref{weaksuper} and taking \eqref{conditiong} into account yields
\begin{align}
    &\fint_{B_r(x_0)}\int_{B_r(x_0)}\frac{|\log(u(x)+d)-\log(u(y)+d)|^p}{|x-y|^{sp}}\frac{w(x)w(y)}{w(B_{x,y})}\;dx\;dy\nonumber\\
    &\leq \frac{C}{r^{sp}}\Big\{1+d^{1-p}\Big(\frac{r}{R}\Big)^{sp}\Tail^{p-1}(u_-;x_0,R)+d^{1-p}r^{sp}\Big(\fint_{B_{2r}(x_0)}\Big(\frac{|f|}{w}\Big)^qw\;dx\Big)^\frac{1}{q}\Big\},
\end{align}
for some constant $C=C(n,s,p,\lambda,\Lambda,M,[w]_p)>0$.
\end{proof}

\subsection{Expansion of positivity}
\begin{Lemma}\label{expansionofpositivity}
     Let $u$ be a weak supersolution of (\ref{ME}) such that $u\geq 0$ in $B_R(x_0)\Subset\Omega$. Let $k\geq 0$ and assume that there exists a constant $\tau\in(0,1)$ such that 
    \begin{align}\label{density}
        w(\{B_{2r}(x_0):u\geq k\})\geq \tau w(B_{2r}(x_0),
    \end{align}
    for some $0<r<\frac{R}{4}$. Then there exists a constant $\theta=\theta(n,p,q,s,\tau,\lambda,\Lambda,M,[w]_p)\in (0,\frac{1}{4})$ such that 
    \begin{align}\label{densityconclusion}
        \inf_{B_r(x_0)}u\geq \theta k-\Big(\frac{r}{R}\Big)^{sp'}\Tail(u_-;x_0,R)-r^{sp'}\Big(\fint_{B_{2r}(x_0)}\Big(\frac{|f|}{w}\Big)^qw\;dx\Big)^\frac{1}{q(p-1)},
    \end{align}
    where $M$ and $\Tail$ are given in (\ref{conditiong}) and \eqref{tail}, respectively.
\end{Lemma}
\begin{proof}
 We split the proof into two steps.\\
\textbf{Step-I:} In this step, we show that for every $\delta\in (0,\frac{1}{4})$ and for every $\epsilon>0$, there exists $C=C(n,p,q,s,\lambda,\Lambda,M,[w]_p)>0$ such that 
\begin{align}\label{L0}
    \frac{w(\{B_{2r}(x_0):u\leq 2\delta k-\frac{d}{2}-\epsilon\})}{w(B_{2r}(x_0))}\leq \frac{C}{\tau\log(\frac{1}{2\delta})},
\end{align}
where
\begin{align}\label{assumption}
    d:=\Big(\frac{r}{R}\Big)^{sp'}\Tail(u_-;x_0,R)+r^{sp'}\Big(\fint_{B_{2r}(x_0)}\Big(\frac{|f|}{w}\Big)^qw\;dx\Big)^\frac{1}{q(p-1)}.
\end{align}
To this end, we denote $t_\epsilon=\frac{d}{2}+\epsilon>0$. Utilizing Lemma \ref{LES}, we get
\begin{align}
    \fint_{B_{2r}(x_0)}\int_{B_{2r}(x_0)}\frac{|\log(u(x)+t_\epsilon)-\log(u(y)+t_\epsilon)|^p}{|x-y|^{sp}}\frac{w(x)w(y)}{w(B_{x,y})}\;dx\;dy\leq \frac{C}{r^{sp}},
\end{align}
for some constant $C=C(n,s,p,\lambda,\Lambda,M,[w]_p)>0$. Now we define $$v:=\min\Big[\log(\frac{1}{2\delta}),\Big\{\log\Big(\frac{k+t_\epsilon}{u(x)+t_\epsilon}\Big)\Big\}_+\Big].$$
Note that, $v=0$ if and only if $u\geq k$. Moreover, 
\begin{align}\label{L1}
     &\fint_{B_{2r}(x_0)}\int_{B_{2r}(x_0)}\frac{|v(x)-v(y)|^p}{|x-y|^{sp}}\frac{w(x)w(y)}{w(B_{x,y})}\;dx\;dy\nonumber\\
    &\leq \fint_{B_{2r}(x_0)}\int_{B_{2r}(x_0)}\frac{|\log(u(x)+t_\epsilon)-\log(u(y)+t_\epsilon)|^p}{|x-y|^{sp}}\frac{w(x)w(y)}{w(B_{x,y})}\;dx\;dy\leq \frac{C}{r^{sp}},
\end{align}
for some constant $C=C(n,s,p,\lambda,\Lambda,[w]_p,M)>0$. Using H\"{o}lder's inequality, Theorem \ref{SPI} and estimate (\ref{L1}), we deduce
 \begin{align}\label{LL}
     \fint_{B_{2r}(x_0)}|v-(v)_{B_{2r}(x_0)}|~w\;dx&\leq \Big(\fint_{B_{2r}(x_0)}|v-(v)_{B_{2r}(x_0)}|^{\kappa p}w\;dx\Big)^\frac{1}{\kappa p}\nonumber\\
     &\leq Cr^s\Big(\fint_{B_{2r}(x_0)}\int_{B_{2r}(x_0)}\frac{|v(x)-v(y)|^p}{|x-y|^{sp}}\frac{w(x)w(y)}{w(B_{x,y})}\;dx\;dy\Big)^\frac{1}{p}\nonumber\\
     &\leq C,
 \end{align}
for some constant $C=C(n,s,p,\lambda,\Lambda,M,[w]_p)>0$.
Thanks to (\ref{density}), we have 
\begin{align}\label{L2}
    \log(\frac{1}{2\delta})&=\frac{1}{w(\{B_{2r}(x_0): v=0\})}\int_{\{B_{2r}(x_0): v=0\}}\Big(\log(\frac{1}{2\delta})-v\Big)w\;dx\nonumber\\
    &\leq \frac{1}{w(\{B_{2r}(x_0): u\geq k\})}\int_{B_{2r}(x_0)}\Big(\log(\frac{1}{2\delta})-v\Big)w\;dx\nonumber\\
    &\leq \frac{1}{\tau w(B_{2r}(x_0))}\int_{B_{2r}(x_0)}\Big(\log(\frac{1}{2\delta})-v\Big)w\;dx=\frac{1}{\tau}\Big(\log(\frac{1}{2\delta})-(v)_{B_{2r}(x_0)}\Big).
\end{align}
Integrating both sides of (\ref{L2}) over $\{B_{2r}(x_0):v=\log(\frac{1}{2\delta})\}$, and using \eqref{LL}, one has
\begin{align}
    \log(\frac{1}{2\delta})w(\{B_{2r}(x_0):v=\log(\frac{1}{2\delta})\})&\leq \frac{1}{\tau}\int_{\{B_{2r}(x_0):v=\log(\frac{1}{2\delta})\}}\Big(\log(\frac{1}{2\delta})-(v)_{B_{2r}(x_0)}\Big)w\;dx\nonumber\\
    &=\frac{1}{\tau}\int_{\{B_{2r}(x_0):v=\log(\frac{1}{2\delta})\}}\Big(v-(v)_{B_{2r}(x_0)}\Big)w\;dx\nonumber\\
    &\leq \frac{1}{\tau}\int_{B_{2r}(x_0)}|v-(v)_{B_{2r}(x_0)}|w\;dx\leq \frac{C}{\tau}w(B_{2r}(x_0)),
\end{align}
which yields
\begin{align}\label{L3}
    \frac{w(\{B_{2r}(x_0):v=\log(\frac{1}{2\delta})\})}{w(B_{2r}(x_0))}\leq \frac{C}{\tau \log(\frac{1}{2\delta})},
\end{align}
for some constant $C=C(n,s,p,\lambda,\Lambda,[w]_p,M)>0$. Finally, we observe that $v(x)=\log(\frac{1}{2\delta})$ whenever $u\leq 2\delta k-\frac{d}{2}-\epsilon$. Thus, (\ref{L3}) reveals (\ref{L0}).\\
\textbf{Step-II:} We aim to show that for every $\epsilon>0$, there exists a constant $\theta=\theta(n,p,q,s,M,\Lambda,[w]_p)\in (0,\frac{1}{4})$ such that
\begin{align}\label{SR2}
    \inf_{B_r(x_0)} u\geq \theta k-d-2\epsilon.
\end{align}
To this end, without loss of generality, we assume that 
\begin{align}\label{SR3}
    \theta k>d+2\epsilon,
\end{align}
since otherwise the estimate (\ref{SR2}) is trivially follows from the fact that $u\geq 0$ in $B_R(x_0)$.
For $j\in\mathbb{N}\cup\{0\}$, we define $r_j=(1+2^{-j})r$, $\Tilde{r_j}=\frac{r_j+r_{j+1}}{2}$ and $B_j=B_{r_j}(x_0)$, $\Tilde{B}_j=B_{\Tilde{r}_j}(x_0)$. For $\theta\in(0,\frac{1}{4})$ satisfying (\ref{SR3}), we also define $k_j=(1+2^{-j-1})\theta k$ and $\Tilde{k}_j=\frac{k_j+k_{j+1}}{2}$. Set $u_j=(k_j-u)_+$ and $\Tilde{u}_j=(\Tilde{k}_j-u)_+$. It is clear that $r\leq r_{j+1}\leq \Tilde{r}_j\leq r_{j}\leq 2r$, $d\leq\theta k\leq k_{j+1}\leq \Tilde{k}_j\leq k_{j}\leq \frac{3\theta k}{2}$, and hence $u_{j+1}\leq \Tilde{u}_j\leq u_{j}$. Let $\varphi_j\in C^\infty_c(\Tilde{B}_j(x_0))$ be a nonnegative function such that $0\leq \varphi_j\leq 1$, $|\nabla\varphi_j|\leq \frac{2^{j+1}}{r_j}$ in $B_j$ and $\varphi_j\equiv 1$ in $B_{j+1}$. Now, we define a sequence of positive reals $\{A_j\}_{j=0}^{\infty}$ such that $$A_j:=\frac{w(\{B_j:u\leq k_j\})}{w(B_j)}.$$ In order to show that $A_j$ satisfies the assumption of Lemma \ref{seqconv}, using Theorem \ref{SPI}, Lemma \ref{Energy}, triangle inequality, H\"{o}lder's inequality and the properties of $\varphi_j$, we estimate the following:
\begin{align}\label{SA1}
    A_{j+1}^\frac{1}{\kappa}(k_j-k_{j+1})^p&= \Big(\frac{1}{w(B_{j+1})}\int_{\{B_{j+1}:u\leq k_{j+1}\}}(k_j-k_{j+1})^{p\kappa}\;w\;dx\Big)^\frac{1}{\kappa}\nonumber\\
    &\leq \Big(\frac{1}{w(B_{j+1})}\int_{\{B_{j+1}:u\leq k_{j+1}\}}(k_j-u)^{p\kappa}\;w\;dx\Big)^\frac{1}{\kappa}\nonumber\\
    &\leq \Big(\fint_{B_{j+1}}u_j^{p\kappa}\;w\;dx\Big)^\frac{1}{\kappa}\nonumber\\
    &\leq C\Big(\fint_{B_{j}}(\varphi_ju_j)^{p\kappa}\;w\;dx\Big)^\frac{1}{\kappa}\nonumber\\
    &\leq C\Big(\fint_{B_{j}}|\varphi_ju_j-(\varphi_ju_j)_{B_j}|^{p\kappa}\;w\;dx\Big)^\frac{1}{\kappa}+C(\varphi_ju_j)_{B_j}^p\nonumber\\
    &\leq C\Big(\fint_{B_{j}}|\varphi_ju_j-(\varphi_ju_j)_{B_j}|^{p\kappa}\;w\;dx\Big)^\frac{1}{\kappa}+C\fint_{B_j}|\varphi_ju_j|^p\;w\;dx\nonumber\\
    &\leq Cr_j^{sp}\fint_{B_j}\int_{B_j}\frac{|\varphi_ju_j(x)-\varphi_ju_j(y)|^p}{|x-y|^{sp}}\frac{w(x)w(y)}{w(B_{x,y})}\;dx\;dy\nonumber\\
    &+C\fint_{B_j}|\varphi_ju_j|^pw\;dx\nonumber\\
    &\leq Cr_j^{sp}(I_1+I_2+I_3+I_4)+CI_5,
\end{align}
for some constant $C=C(n,p,s,\lambda,\Lambda,[w]_p,M)>0$, where
$$I_1:=\fint_{B_j}\int_{B_j}\Big(\frac{|\varphi_j(x)-\varphi_j(y)|\max\{u_j(x),u_j(y)\}}{|x-y|^{s}}\Big)^p\frac{ w(x)w(y)}{w(B_{x,y})}\;dx\;dy,$$
$$I_2:=\Big(\fint_{B_j}u_j\varphi_j^p w\;dx\Big)\sup_{y\in \supp (\Tilde{B}_j)}\int_{\R^n\setminus B_j}\frac{|u_j(x)|^{p-1}}{|x-y|^{sp}}\frac{w(x)}{w(B_{x,y})}\;dx,$$
$$I_3:=\fint_{B_j}|f|u_j\varphi_j^p\;dx,\;I_4:=\fint_{B_j}|g|~|u|^{p-1}u_j\varphi_j^p\;dx,\mbox{ and }I_5:=\fint_{B_j}|\varphi_ju_j|^pw\;dx.$$
\textbf{Estimate of $I_1$:} Using Lemma \ref{intlem}, we deduce
\begin{align}\label{SA3}
    I_1&\leq \frac{C2^{jp}}{r_j^p}\fint_{B_j}\int_{B_j}u_j^p(y)|x-y|^{p-sp}\frac{ w(x)w(y)}{w(B_{x,y})}\;dx\;dy\leq \frac{C2^{jp}k_j^p}{r_j^{sp}}A_j,
\end{align}
where $C=C(n,p,s,[w]_p)>0$.\\
\textbf{Estimate of $I_2$:}
Using (\ref{T17}) and (\ref{T18}), proceeding as in (\ref{T19}) one has
\begin{align}\label{S1}
    I_2&\leq C2^{j(p+sp+np)}k_jA_j\int_{\R^n\setminus B_j}\frac{|u_j(x)|^{p-1}}{|x-x_0|^{sp}}\frac{w(x)}{w(B_{x,x_0})}\;dx\nonumber\\
    &\leq C2^{j(p+sp+np)}k_jA_j\int_{\R^n\setminus B_j}\frac{(k_j+(u(x))_-)^{p-1}}{|x-x_0|^{sp}}\frac{w(x)}{w(B_{x,x_0})}\;dx\nonumber\\
    &\leq C2^{j(p+sp+np)}k_jA_j\Big(\int_{\R^n\setminus B_j}\frac{k_j^{p-1}}{|x-x_0|^{sp}}\frac{w(x)}{w(B_{x,x_0})}\;dx+\int_{\R^n\setminus B_j}\frac{{(u(x))_-}^{p-1}}{|x-x_0|^{sp}}\frac{w(x)}{w(B_{x,x_0})}\;dx\Big),
\end{align}
where $C=C(n,s,p,[w]_p)>0$ is some constant.
Due to Lemma \ref{intlem} and the facts $u\geq 0$ in $B_R(x_0)$ and $k_j^{p-1}\geq d^{p-1}\geq \Big(\frac{r}{R}\Big)^{sp}\Tail^{p-1}(u_-;x_0,R)$; the estimate (\ref{S1}) reveals
\begin{align}\label{SA4}
    I_2\leq C2^{j(p+sp+np)}k_jA_j\Big(\frac{k_j^{p-1}}{r_j^{sp}}+\frac{\Tail^{p-1}(u_-;x_0,R)}{R^{sp}}\Big)&\leq C2^{j(p+sp+np)}k_jA_j\Big(\frac{k_j^{p-1}}{r_j^{sp}}+\frac{k_j^{p-1}}{r^{sp}}\Big)\nonumber\\
    &\leq \frac{C2^{j(p+sp+np)}k_jA_j}{r_j^{sp}}\Big(k_j^{p-1}+k_j^{p-1}(\frac{r_j}{r})^{sp}\Big)\nonumber\\
    &\leq \frac{C2^{j(p+sp+np)}k_j^p}{r_j^{sp}}A_j,
\end{align}
for some constant $C=C(n,p,s,[w]_p)>0$.\\
\textbf{Estimate of $I_3$:}
We use $k_j^{p-1}\geq d^{p-1}\geq r^{sp}\Big(\fint_{B_{2r}(x_0)}\Big(\frac{|f|}{w}\Big)^qw\;dx\Big)^\frac{1}{q}$ and H\"{o}lder inequality to obtain the following:
\begin{align}\label{SA5}
    I_3\leq \fint_{B_j}|f|u_j\varphi_j^p\;dx&\leq k_j\fint_{B_j}\Big(\frac{|f|}{w}\Big)\chi_{\{B_j:u\leq k_j\}}w\;dx\leq k_j\Big(\fint_{B_j}\Big(\frac{|f|}{w}\Big)^qw\;dx\Big)^\frac{1}{q}A_j^{1-\frac{1}{q}}\nonumber\\
    &\leq Ck_j\Big(\fint_{B_{2r}(x_0)}\Big(\frac{|f|}{w}\Big)^qw\;dx\Big)^\frac{1}{q}A_j^{1-\frac{1}{q}}\nonumber\\
    &\leq \frac{Ck_j^p}{r_j^{sp}}A_j^{1-\frac{1}{q}},
\end{align}
for some constant $C=C(n,p,[w]_p)>0$.\\
\textbf{Estimate of $I_4$:} Utilizing (\ref{conditiong}), we have
\begin{align}\label{SA6}
    I_4\leq \fint_{B_j}|g|~|u|^{p-1}u_j\;dx\leq k_j^p \Big(\fint_{B_j}|\frac{g}{w}|^qw\;dx\Big)^\frac{1}{q}A_j^{1-\frac{1}{q}}\leq \frac{M k_j^p}{r_j^{sp}}A_j^{1-\frac{1}{q}}.
\end{align}
\textbf{Estimate of $I_5$:} Using $u_j\leq k_j$ and $0\leq \phi_j\leq 1$, we deduce 
\begin{align}\label{RR}
    I_5\leq k_j^pA_j
\end{align}

Incorporating (\ref{SA3}), (\ref{SA4}), (\ref{SA5}), (\ref{SA6}) and \eqref{RR} into (\ref{SA1}), we obtain
\begin{align}\label{SA7}
    A_{j+1}^\frac{1}{\kappa}(k_j-k_{j+1})^p\leq C2^{j(p+np+sp)}k_j^p\Big(A_j+A_j^{1-\frac{1}{q}}\Big)\leq C2^{j(p+np+sp)}k_j^pA_j^{1-\frac{1}{q}},
\end{align}
for some constant $C=C(n,p,q,s,\lambda,\Lambda,M,[w]_p)>0$. In the last inequality, we used the fact that $A_j\leq 1$. Thus, (\ref{SA7}) yields
\begin{align}
    A_{j+1}\leq C2^{j(p+np+sp)\kappa}\Big(\frac{k_j}{k_j-k_{j+1}}\Big)^{p\kappa}A_j^{(1-\frac{1}{q})\kappa}\leq C2^{j(2p+np+sp)\kappa}A_j^{(1-\frac{1}{q})\kappa},
\end{align}
for some constant $C=C(n,p,q,s,\lambda,\Lambda,M,[w]_p)>0$. Therefore, $\{A_j\}_{j=0}^\infty$ satisfies the assumption of Lemma \ref{seqconv} with $a=C$, $b=2^{(2p+np+sp)\kappa}>1$ and $\beta=(1-\frac{1}{q})\kappa-1>0$ (as $q>\kappa'$). Moreover, since $d<\theta k-2\epsilon$, $k_0=\frac{3\theta k}{2}\leq 2\theta k-\frac{d}{2}-\epsilon$, thus using \eqref{L0}, we conclude that there exists a constant $C=C(n,s,p,q,\lambda,\Lambda,[w]_p,M)>0$ such that
$$A_0\leq \frac{w(\{B_{2r}(x_0):u\leq 2\theta k-\frac{d}{2}-\epsilon\})}{w(B_{2r}(x_0))}\leq \frac{C}{\tau\log(\frac{1}{2\theta})}$$
for all $\theta\in (0,\frac{1}{4})$ satisfying (\ref{SR3}).
Choose $0<\theta<\frac{1}{4}$, sufficiently small, such that $\frac{C}{\tau\log(\frac{1}{2\theta})}\leq a^{-\frac{1}{\beta}}b^{-\frac{1}{\beta^2}}$. Hence, by Lemma \ref{seqconv} we conclude that $A_j\to 0$ as $j\to\infty$ and consequently, $\inf_{B_r(x_0)}u\geq \theta k$. Thus, the proof is complete.
\end{proof}

\subsection{Tail Estimate}

\begin{Lemma}[Tail estimate for supersolutions]\label{Tailestimate}
     Let $u$ be a supersolution of equation (\ref{ME}) such that $u\geq 0$ in $B_R(x_0)\Subset\Omega$. Then there exists a constant $C=C(n,p,s,\lambda,\Lambda,M,[w]_p)>0$ such that
    \begin{align}
        \Tail(u_+;x_0,r)\leq C\Big\{\sup_{B_r(x_0)}u+\Big(\frac{r}{R}\Big)^{sp'}\Tail(u_-;x_0,R)+r^{sp'}\Big(\fint_{B_r(x_0)}\Big(\frac{|f|}{w}\Big)^qw\;dx\Big)^\frac{1}{q(p-1)}\Big\},
    \end{align}
    for every $0<r\leq R$.
\end{Lemma}
\begin{proof}
    Let $\psi\in C^\infty_c(B_r(x_0))$ be a nonnegative function such that $0\leq \psi\leq 1$, $|\nabla\psi|\leq \frac{8}{r}$ in $B_r(x_0)$ and $\psi\equiv 1$ in $B_\frac{r}{2}(x_0)$. Define $l:=\sup_{B_r(x_0)} u$ and $v:=u-2l$. Incorporating $\varphi=v\psi^p$ as a test function in \eqref{defeqn} and using (\ref{F}), we obtain
    \begin{align}\label{supertail}
        I_1\leq I_2+I_3,
    \end{align}
    where 
    $$I_1:=\int_{\R^n}\int_{\R^n}\frac{|u(x)-u(y)|^{p-2}(u(x)-u(y))(\varphi(x)-\varphi(y))}{|x-y|^{sp}}K(x,y)\;dx\;dy,$$
$$I_2:=\int_{B_r(x_0)}|g|~|u|^{p-1}~|\varphi| \;dx,\quad\mbox{ and }\quad I_3:=\int_{B_r(x_0)}|f||\varphi|\;dx.$$
\textbf{Estimate of $I_1$:} Proceeding as in \cite[pages 1827-1828]{Kussi14}, we obtain 
\begin{align}\label{NN1}
    I_1\geq Clr^{-sp}\Tail^{p-1}(u_+;x_0,r)w(B_r(x_0))&-ClR^{-sp}\Tail^{p-1}(u_-;x_0,R)w(B_r(x_0))\nonumber\\
    &-Cl^pr^{sp}w(B_r(x_0)),
\end{align}
for some constant $C=C(n,p,s,\lambda,\Lambda,[w]_p)>0$.\\
\textbf{Estimates of $I_2$ and $I_3$:} Since $u\leq l$ and $|v|\leq 2l$ in $B_r(x_0)$, we have 
\begin{align}
    |I_2|\leq 2l^p\int_{B_r(x_0)}|g|\;dx\leq 2l^p w(B_r(x_0))\Big(\fint_{B_r(x_0)} |\frac{g}{w}|^q w\;dx\Big)^\frac{1}{q},
\end{align}
and
\begin{align}\label{NN2}
    |I_3|\leq 2l w(B_r(x_0))\Big(\fint_{B_r(x_0)} \Big(\frac{|f|}{w}\Big)^q w\;dx\Big)^\frac{1}{q}.
\end{align}
Substituting the above estimates (\ref{NN1})-(\ref{NN2}) into (\ref{supertail}) and using (\ref{conditiong}) we obtain
\begin{align}\label{tailf1}
    \Tail^{p-1}(u_+;x_0,r)&\leq C\Big\{l^{p-1}+\Big(\frac{r}{R}\Big)^{sp}\Tail^{p-1}(u_-;x_0,R)\nonumber\\
    &+l^{p-1}r^{sp}\Big(\fint_{B_r(x_0)} |\frac{g}{w}|^q w\;dx\Big)^\frac{1}{q}+r^{sp}\Big(\fint_{B_r(x_0)} \Big(\frac{|f|}{w}\Big)^q w\;dx\Big)^\frac{1}{q}\Big\}\nonumber\\
    &\leq C\Big\{l^{p-1}+\Big(\frac{r}{R}\Big)^{sp}\Tail^{p-1}(u_-;x_0,R)+r^{sp}\Big(\fint_{B_r(x_0)} \Big(\frac{|f|}{w}\Big)^q w\;dx\Big)^\frac{1}{q}\Big\},
\end{align}
where $C=C(n,p,s,\lambda,\Lambda,M,[w]_p)>0$ is a constant.
Thus, (\ref{tailf1}) yields
    $$\Tail(u_+;x_0,r)\leq C\Big\{l+\Big(\frac{r}{R}\Big)^{sp'}\Tail(u_-;x_0,R)+r^{sp'}\Big(\fint_{B_r(x_0)} \Big(\frac{|f|}{w}\Big)^q w\;dx\Big)^\frac{1}{q(p-1)}\Big\}.$$ This completes the proof.
\end{proof}
\subsection{De Giorgi-type lemma}
\begin{Lemma}\label{DGL}
    Suppose that $\mathcal{F}$ satisfies (\ref{F}) such that $f/w,\; g/w \in L^q_{\mathrm{loc}}(\Omega,w)$ with $q>k'$ and $f,g$ satisfy condition \eqref{conditiong}. Let $u$ be a weak supersolution of equation (\ref{ME}) which is bounded below in $\R^n$. Let $B_r(x_0)\Subset\Omega$, $\mu_1\leq \inf_{B_r(x_0)}u$, $\mu_2\leq \inf_{\R^n}u$, and $\delta\in (0,1),\;L>0$. Then there exists $\sigma=\sigma(n,s,p,q,\mu_1,\mu_2,\delta,\lambda,\Lambda,[w]_p,M)\in(0,1)$ such that if $$w(\{B_r(x_0):u\leq \mu_1+L\})\leq \sigma w(B_r(x_0)),$$
then $u\geq \mu_1+\delta L$ in $B_{\frac{r}{2}}(x_0)$.
\end{Lemma}
\begin{proof}
    For $i\in \N\cup\{0\}$, we denote $r_i:=(1+2^{-i})\frac{r}{2}$, $\Tilde{r}_i:=\frac{r_i+r_{i+1}}{2}$, $B_{i}:=B_{r_i}(x_0)$, and $\Tilde{B}_i:=B_{\Tilde{r}_i}(x_0)$. We further define $k_i:=\mu_1+L+(1-2^{-i})(\delta-1)L$, $\Tilde{k}_i:=\frac{k_i+k_{i+1}}{2}$. Let $u_i:=(k_i-u)_+$ and $\Tilde{u}_i:=(\Tilde{k}_i-u)_+$. We observe that 
    \begin{align}\label{boundofu}
        u_i\leq \Tilde{L}:=\max\{(\mu_1+L-\mu_2)_+,1\}.
    \end{align}
    It is clear that $u_{i+1}\leq \Tilde{u}_i\leq u_i$. Let $\varphi\in C_c^\infty(B_i)$ be a nonnegative function such that $0\leq \varphi_i\leq 1$, $|\nabla\varphi_i|\leq \frac{2^{i+1}}{r_i}$ in $B_i$ and $\varphi_i\equiv 1$ in $\Tilde{B}_i$ and . We define a sequence $\{A_i\}_{i=0}^\infty$ by $$A_i:=\frac{w(\{B_i: u\leq k_i\})}{w(B_i)}.$$
    We claim that this sequence satisfies the assumption of Lemma \ref{seqconv}. To this end, using Lemma \ref{Energy}, we estimate the following integral:
\begin{align}\label{SAA1}
    A_{i+1}^\frac{1}{\kappa}(k_i-k_{i+1})^p&= \Big(\frac{1}{w(B_{i+1})}\int_{\{B_{i+1}:u\leq k_{i+1}\}}(k_i-k_{i+1})^{p\kappa}\;w\;dx\Big)^\frac{1}{\kappa}\nonumber\\
    &\leq \Big(\frac{1}{w(B_{i+1})}\int_{\{B_{i+1}:u\leq k_{i+1}\}}(k_i-u)^{p\kappa}\;w\;dx\Big)^\frac{1}{\kappa}\nonumber\\
    &\leq \Big(\fint_{B_{i+1}}u_i^{p\kappa}\;w\;dx\Big)^\frac{1}{\kappa}\nonumber\\
    &\leq C\Big(\fint_{B_{i}}(\varphi_iu_i)^{p\kappa}\;w\;dx\Big)^\frac{1}{\kappa}\nonumber\\
&\leq C(p)\Big\{\Big(\fint_{B_{i}}|\varphi_iu_{i}-(\varphi_iu_{i})_{B_i}|^{\kappa p}\;w\;dx\Big)^\frac{1}{\kappa}+\fint_{B_i}|\varphi_iu_{i}|^pw\;dx\Big\}\nonumber\\ 
    &\leq Cr^{sp}\fint_{B_r(x_0)}\int_{B_r(x_0)}\frac{|\varphi_iu_i(x)-\varphi_iu_i(y)|^p}{|x-y|^{sp}}\frac{w(x)w(y)}{w(B_{x,y})}\;dx\;dy\nonumber\\
    &+C\fint_{B_i}|\varphi_iu_{i}|^pw\;dx\nonumber\\
    &\leq Cr^{sp}(I_1+I_2+I_3+I_4)+CI_5
\end{align}
for some constant $C=C(n,p,\lambda,\Lambda,[w]_p)>0$. Here,
$$I_1:=\fint_{B_i}\int_{B_i}\Big(\frac{|\varphi_i(x)-\varphi_i(y)|\max\{u_i(x),u_i(y)\}}{|x-y|^{s}}\Big)^p\frac{ w(x)w(y)}{w(B_{x,y})}\;dx\;dy,$$
$$I_2:=\Big(\fint_{B_i}u_i\varphi_i^p w\;dx\Big)\sup_{y\in \supp (\Tilde{B}_i)}\int_{\R^n\setminus B_i}\frac{|u_i(x)|^{p-1}}{|x-y|^{sp}}\frac{w(x)}{w(B_{x,y})}\;dx,$$
$$I_3:=\fint_{B_i}|f|u_i\varphi_i^p\;dx,\;I_4=\fint_{B_i}|g|~|u|^{p-2}uu_i\varphi_i^p\;dx,\mbox{ and }I_5:=\fint_{B_i}|\varphi_iu_{i}|^pw\;dx.$$
\textbf{Estimate of $I_1$:} Applying the mean value theorem, Lemma \ref{intlem} and (\ref{boundofu}), we deduce
\begin{align}\label{SAA4}
    I_1&\leq \frac{C2^{ip}}{r_i^p}\fint_{B_i}\Big(\int_{B_i}|x-y|^{p-sp}\frac{ w(x)}{w(B_{x,y})}\;dx\Big)u_i^p(y)w(y)\;dy\nonumber\\
    &\leq \frac{C2^{ip}}{r_i^p}\fint_{B_i}\Big(\int_{B_{2r_i}(y)}|x-y|^{p-sp}\frac{ w(x)}{w(B_{x,y})}\;dx\Big)u_i^p(y)w(y)\;dy\nonumber\\
    &\leq \frac{C2^{ip}}{r_i^{sp}}\fint_{B_i}u_i^p(y)w(y)\;dy\leq \frac{C2^{ip}\Tilde{L}^p}{r_i^{sp}}A_i,
\end{align}
where $C=C(n,p,s,[w]_p)>0$.\\
\textbf{Estimate of $I_2$:}
Using (\ref{T17}) and (\ref{T18}), proceeding as in (\ref{T19}) one has
\begin{align}\label{SS1}
    I_2&\leq C2^{i(p+sp+np)}\Tilde{L}A_i\int_{\R^n\setminus B_i}\frac{|u_i(x)|^{p-1}}{|x-x_0|^{sp}}\frac{w(x)}{w(B_{x,x_0})}\;dx\nonumber\\
    &\leq \frac{C2^{i(p+sp+np)}\Tilde{L}^p}{r_i^{sp}}A_i
\end{align}
for some constant $C=C(n,p,s,\Lambda,[w]_p)>0$.\\
\textbf{Estimate of $I_3$:}
Using H\"{o}lder's inequality and (\ref{conditiong}) to obtain the following:
\begin{align}\label{SAA5}
    I_3\leq \fint_{B_i}|f|u_i\varphi_i^p\;dx&\leq \Tilde{L}\Big(\fint_{B_i}\Big(\frac{|f|}{w}\Big)^qw\;dx\Big)^\frac{1}{q}A_i^{1-\frac{1}{q}}\nonumber\\
    &\leq \frac{M\Tilde{L}}{r_i^{sp}}A_i^{1-\frac{1}{q}}\leq \frac{M\Tilde{L}^p}{r_i^{sp}}A_i^{1-\frac{1}{q}},
\end{align}
where we have used the fact $\Tilde{L}\geq 1$.\\
\textbf{Estimate of $I_4$:} Utilizing (\ref{conditiong}), we have
\begin{align}\label{SAA6}
    I_4\leq \fint_{B_i}|g|~|u|^{p-1}u_i\;dx\leq \Tilde{L}^p \Big(\fint_{B_i}|\frac{g}{w}|^qw\;dx\Big)^\frac{1}{q}A_i^{1-\frac{1}{q}}\leq \frac{M \Tilde{L}^p}{r_i^{sp}}A_i^{1-\frac{1}{q}}
\end{align}
\textbf{Estimate of $I_5$:} Using the definition of $\varphi_i$ and the fact $u_i\leq \Tilde{L}$, we get 
\begin{align}\label{RR2}
    I_5\leq \Tilde{L}^pA_i
\end{align}
Incorporating (\ref{SAA4}), (\ref{SS1}), (\ref{SAA5}), (\ref{SAA6}) and \eqref{RR2} into (\ref{SAA1}), we obtain 
\begin{align}\label{SAA7}
    A_{i+1}^\frac{1}{\kappa}(k_i-k_{i+1})^p\leq C2^{i(p+np+sp)}\Tilde{L}^p\Big(A_i+A_i^{1-\frac{1}{q}}\Big)\leq C2^{i(p+np+sp)}A_i^{1-\frac{1}{q}},
\end{align}
for some constant $C=C(n,p,q,s,\mu_1,\mu_2,L,\Lambda,M,[w]_p)>0$.
 In the last inequality, we used the fact that $A_i\leq 1$. Thus, (\ref{SAA7}) yields
\begin{align}
    A_{i+1}\leq C2^{i(p+np+sp)\kappa}\Big(\frac{1}{k_i-k_{i+1}}\Big)^{p\kappa}A_i^{(1-\frac{1}{q})\kappa}\leq C2^{i(2p+np+sp)\kappa}A_i^{(1-\frac{1}{q})\kappa},
\end{align}
for some constant $C=C(n,p,q,s,\delta,\mu_1,\mu_2,L,\Lambda,M,[w]_p)>0$. Therefore, $A_i$ satisfies the assumption of Lemma \ref{seqconv} with $a=C$, $b=2^{(2p+np+sp)\kappa}>1$, and $\beta=(1-\frac{1}{q})\kappa-1>0$ (as $q>\kappa'$). We choose $\sigma:=a^{-\frac{1}{\beta}}b^{-\frac{1}{\beta^2}}$. Thus, by Lemma \ref{seqconv}, if $A_0\leq \sigma$, then $A_i\to 0$ as $i\to\infty$. Consequently, $u\geq \mu_1+\delta L$ in $B_\frac{r}{2}(x_0)$.
\end{proof}

\section{Proof of main results}

\subsection{Local Boundedness}

\begin{proof}[Proof of Theorem \ref{localbdd}]
For $j\in\mathbb{N}\cup\{0\}$, we define $$r_j=(1+2^{-j})\frac{r}{2},\;\Tilde{r_j}=\frac{r_j+r_{j+1}}{2} \mbox{ and } B_j=B_{r_j}(x_0),\;\Tilde{B}_j=B_{\Tilde{r}_j}(x_0).$$ 
For $k>0$, we also define $k_j=(1-2^{-j})k,\mbox{ and }\;\Tilde{k}_j=\frac{k_j+k_{j+1}}{2}.$ Set $u_j:=(u-k_j)_+,\;\Tilde{u}_j:=(u-\Tilde{k}_j)_+.$
Note that $r_{j+1}\leq \Tilde{r}_j\leq r_{j}$, $k_j\leq \Tilde{k}_j\leq k_{j+1}$, which ensures $u_{j+1}\leq \Tilde{u}_j\leq u_j$. Let $\varphi_j\in C^\infty_c(\Tilde{B}_j(x_0))$ be a nonnegative function such that $0\leq \varphi_j\leq 1$, $|\nabla\varphi_j|\leq \frac{2^{j+1}}{r_j}$ in $B_j$ and $\varphi_j\equiv 1$ in $B_{j+1}$. Using the fact $\Tilde{u}_j\geq k_{j+1}-\Tilde{k}_j=\frac{k}{2^{j+2}}$ in $\supp(u_{j+1})$ and (\ref{comparingmeasure}), we estimate the following integral:
\begin{align}\label{T11}
    \Big(\fint_{B_{j+1}}u_{j+1}^p\;w\;dx\Big)^\frac{1}{\kappa}&\leq \Big(\fint_{B_{j+1}}\Tilde{u}_{j}^p\Big(\frac{2^{j+2}\Tilde{u}_{j}}{k}\Big)^{p(\kappa-1)}\;w\;dx\Big)^\frac{1}{\kappa}\nonumber\\
    &\leq \Big(\frac{2^{j+2}}{k}\Big)^\frac{p(\kappa-1)}{\kappa}\Big(\fint_{B_{j+1}}\Tilde{u}_{j}^{\kappa p}\;w\;dx\Big)^\frac{1}{\kappa}\nonumber\\
    &\leq \Big(\frac{2^{j+2}}{k}\Big)^\frac{p(\kappa-1)}{\kappa}\Big(\frac{w(B_j)}{w(B_{j+1})}\fint_{B_{j}}|\varphi_j\Tilde{u}_{j}|^{\kappa p}\;w\;dx\Big)^\frac{1}{\kappa}\nonumber\\
    &\leq C\Big(\frac{2^{j+2}}{k}\Big)^\frac{p(\kappa-1)}{\kappa}\Big(\fint_{B_{j}}|\varphi_j\Tilde{u}_{j}|^{\kappa p}\;w\;dx\Big)^\frac{1}{\kappa},
\end{align}
for some constant $C=C(n,p,[w]_p)>0$. Due to Theorem \ref{SPI}, we have
\begin{align}\label{T12}
\Big(\fint_{B_{j}}|\varphi_j\Tilde{u}_{j}|^{\kappa p}\;w\;dx\Big)^\frac{1}{\kappa}&\leq C\Big\{\Big(\fint_{B_{j}}|\varphi_j\Tilde{u}_{j}-(\varphi_j\Tilde{u}_{j})_{B_j}|^{\kappa p}\;w\;dx\Big)^\frac{1}{\kappa}+\fint_{B_j}|\varphi_j\Tilde{u}_{j}|^pw\;dx\Big\}\nonumber\\
&\leq Cr_j^{sp} \fint_{B_{j}}\int_{B_{j}}\frac{|\Tilde{u}_j(x)\varphi_j(x)-\Tilde{u}_j(y)\varphi_j(y)|^p}{|x-y|^{sp}}\frac{w(x)w(y)}{w(B_{x,y})}\;dx\;dy\nonumber\\
&+C\fint_{B_j}|\varphi_j\Tilde{u}_{j}|^pw\;dx.
\end{align}
for some constant $C=C(n,p,[w]_p)>0$. Utilizing Lemma \ref{Energy}, we deduce
\begin{align}\label{T13}
   \Big(\fint_{B_{j}}|\varphi_j\Tilde{u}_{j}|^{\kappa p}\;w\;dx\Big)^\frac{1}{\kappa}&\leq Cr_j^{sp}\Big(I_1+I_2+I_3+I_4\Big)+CI_5,
\end{align}
where 
$$I_1:=\fint_{B_j}\int_{B_j}\Big(\frac{|\varphi_j(x)-\varphi_j(y)|\max\{\Tilde{u}_j(x),\Tilde{u}_j(y)\}}{|x-y|^{s}}\Big)^p\frac{ w(x)w(y)}{w(B_{x,y})}\;dx\;dy,$$
$$I_2:=\Big(\fint_{B_j}\Tilde{u}_j\varphi_j^p w\;dx\Big)\sup_{y\in \supp (\varphi_j)}\int_{\R^n\setminus B_j}\frac{|\Tilde{u}_j(x)|^{p-1}}{|x-y|^{sp}}\frac{w(x)}{w(B_{x,y})}\;dx,$$
$$I_3:=\fint_{B_j}|f|\Tilde{u}_j\varphi_j^p\;dx,~~~I_4:=\fint_{B_j}|g|~|u|^{p-2}u\Tilde{u}_j\varphi_j^p \;dx,\mbox{ and }I_5:=\fint_{B_j}|\varphi_j\Tilde{u}_{j}|^pw\;dx.$$
Now we estimate each of the terms $I_i$ separately.\\
\textbf{Estimate of $I_1$:} Using Lemma \ref{intlem}, we obtain
\begin{align}\label{T15}
    I_1&\leq \frac{2^{jp}C}{r_j^p}\fint_{B_j}\int_{B_j}|x-y|^{(1-s)p}\Tilde{u}_j(y)^p\frac{ w(x)w(y)}{w(B_{x,y})}\;dx\;dy\nonumber\\
    &\leq \frac{2^{jp}C}{r_j^p}\fint_{B_j}\Tilde{u}_j(y)^p\Big(\int_{B_{2r_j}(x)}|x-y|^{(1-s)p}\frac{ w(x)}{w(B_{x,y})}\;dx\Big)w(y)\;dy\nonumber\\
    &\leq \frac{2^{jp}C}{r_j^{sp}}\fint_{B_j}\Tilde{u}_j(y)^p~w(y)\;dy\leq \frac{2^{jp}C}{r_j^{sp}}\fint_{B_j} u_j^p~w\;dx,
\end{align}
where $C=C(n,p,s,[w]_p)>0$ is a constant. The last inequality holds due to the fact $\Tilde{u}_j\leq u_j$. \\
\textbf{Estimate of $I_2$:} Note that 
\begin{align}\label{note}
    u_j=u-k_j=u-\Tilde{k}_j+\Tilde{k}_j-k_j\geq \Tilde{k}_j-k_j\geq \frac{k_{j+1}-k_j}{2}=\frac{k}{2^{j+2}} \mbox{ in } \supp(\Tilde{u}_j).
\end{align}
Using $0\leq \varphi_j\leq 1$, we deduce
\begin{align}\label{T16}
I_2&=\Big(\fint_{B_j}\Tilde{u}_j\varphi_j^p\;w\;dx\Big)\sup_{y\in \Tilde{B}_j}\int_{\R^n\setminus B_j}\frac{|\Tilde{u}_j(x)|^{p-1}}{|x-y|^{sp}}\frac{w(x)}{w(B_{x,y})}\;dx\nonumber\\
    &\leq \frac{2^{(j+2)(p-1)}}{k^{p-1}}\Big(\fint_{B_j}u_j^{p}w\;dx\Big)\sup_{y\in \Tilde{B}_j}\int_{\R^n\setminus B_j}\frac{|\Tilde{u}_j(x)|^{p-1}}{|x-y|^{sp}}\frac{w(x)}{w(B_{x,y})}\;dx.
\end{align}
For $x\in \R^n\setminus B_j,\;y\in \Tilde{B}_{j}$, we have
\begin{align}\label{T17}
    \frac{|x-x_0|}{|x-y|}\leq 1+\frac{|y-x_0|}{|x-y|}\leq 1+\frac{\Tilde{r}_j}{(r_j-\Tilde{r}_j)}\leq 2^{j+3}.
\end{align}
Furthermore, we have $B_{x,y}\cup B_{x,x_0}\subset B_{3|x-x_0|}(x_0)$. This together with (\ref{comparingmeasure}) and (\ref{T17}) reveals 
\begin{align}\label{T18}
    \frac{w(B_{x,x_0})}{w(B_{x,y})}=\frac{w(B_{x,x_0})}{w(B_{3|x-x_0|}(x_0))}\frac{w(B_{3|x-x_0|}(x_0))}{w(B_{x,y})}&\leq C\Big(\frac{|B_{x,x_0}|}{|B_{3|x-x_0|}(x_0)|}\Big)^\sigma\Big(\frac{|B_{3|x-x_0|}(x_0)|}{|B_{x,y}|}\Big)^p\nonumber\\
    &\leq C\Big(\frac{|x-x_0|}{|x-y|}\Big)^{np}\leq C2^{(j+3)np},
\end{align}
for some constant $C=C(n,p,[w]_p)>0$. Combining (\ref{T17}) and (\ref{T18}), estimate (\ref{T16}) yields
\begin{align}\label{T19}
    I_2&\leq \frac{C2^{(j+2)(p-1)+(j+3)(sp+np)}}{k^{p-1}}\Big(\fint_{B_j}u_j^{p}w\;dx\Big)\int_{\R^n\setminus B_j}\frac{|\Tilde{u}_j(x)|^{p-1}}{|x-x_0|^{sp}}\frac{w(x)}{w(B_{x,x_0})}\;dx\nonumber\\
    &\leq \frac{C2^{j(p+sp+np)}}{r_j^{sp}}\frac{\Tail^{p-1}(\Tilde{u}_j;x_0,r_j)}{k^{p-1}}\Big(\fint_{B_j}u_j^{p}w\;dx\Big)\nonumber\\
    &\leq \frac{C2^{j(p+sp+np)}}{r_j^{sp}}\frac{\Tail^{p-1}(u_+;x_0,\frac{r}{2})}{k^{p-1}}\Big(\fint_{B_j}u_j^{p}w\;dx\Big),
\end{align}
where $C=C(n,s,p,[w]_p)$ is a positive constant.\\
\textbf{Estimate of $I_3$:} Applying H\"{o}lder's inequality, Young's inequality and $q>\kappa'$, we obtain
\begin{align}\label{T20}
    r_j^{sp}I_3&\leq r_j^{sp}\fint_{B_j}\Big|\frac{f}{w}\Big|\Tilde{u}_j\varphi_j^pw\;dx\nonumber\\
    &\leq r_j^{sp}\Big(\fint_{B_j}\Big|\frac{f}{w}\Big|^qw\;dx\Big)^\frac{1}{q}\Big(\fint_{B_j}\Big|\Tilde{u}_j\varphi_j\Big|^{p\kappa}w\;dx\Big)^\frac{1}{p\kappa}\Big(\frac{w(\supp(\Tilde{u}_j\varphi_j) )}{w(B_j)}\Big)^{1-\frac{1}{q}-\frac{1}{p\kappa}}\nonumber\\
    &\leq \epsilon\Big(\fint_{B_j}\Big|\Tilde{u}_j\varphi_j\Big|^{p\kappa}w\;dx\Big)^\frac{1}{\kappa}+C(\epsilon)r_j^{spp'}\Big(\fint_{B_j}\Big|\frac{f}{w}\Big|^qw\;dx\Big)^\frac{p'}{q}\Big(\frac{w(\supp(\Tilde{u}_j\varphi_j) )}{w(B_j)}\Big)^{p'(1-\frac{1}{q}-\frac{1}{p\kappa})}\nonumber\\
    &\leq \epsilon\Big(\fint_{B_j}\Big|\Tilde{u}_j\varphi_j\Big|^{p\kappa}w\;dx\Big)^\frac{1}{\kappa}+C(\epsilon)r_j^{spp'}\Big(\fint_{B_j}\Big|\frac{f}{w}\Big|^qw\;dx\Big)^\frac{p'}{q}\Big(\frac{w(\supp(\Tilde{u}_j\varphi_j) )}{w(B_j)}\Big)^{(1-\frac{1}{q})},
\end{align}
where $\epsilon>0$ is an arbitrary real number. Apply \eqref{note} to obtain
\begin{align}\label{T21}
    \frac{w(\supp(\Tilde{u}_j\varphi_j) )}{w(B_j)}\leq \frac{1}{w(B_j)}\int_{\{B_j:\Tilde{u}_j\geq \Tilde{k}_j\}}w\;dx \leq 
    \frac{2^{(j+2)p}}{k^{p}}\fint_{B_j}u_j^pw\;dx.
\end{align}
Utilizing this fact, (\ref{T20}) gives
\begin{align}\label{T22}
    r_j^{sp}I_3\leq \epsilon\Big(\fint_{B_j}\Big|\Tilde{u}_j\varphi_j\Big|^{p\kappa}w\;dx\Big)^\frac{1}{\kappa}+C(\epsilon,p)r_j^{spp'}\Big(\frac{2^j}{k}\Big)^{p(1-\frac{1}{q})}\Big(\fint_{B_j}\Big|\frac{f}{w}\Big|^qw\;dx\Big)^\frac{p'}{q}\Big(\fint_{B_j}u_j^pw\;dx\Big)^{(1-\frac{1}{q})}.
\end{align}
\textbf{Estimate of $I_4$:} Utilizing the definition of $\Tilde{u}_j$ and $\varphi_j$, we deduce
\begin{align}\label{T23}
   r_j^{sp} I_4&\leq r_j^{sp}\fint_{B_j}|g|~|u|^{p-1}\Tilde{u}_j\varphi_j^p \;dx\leq r_j^{sp}\fint_{B_j}|g|~|\Tilde{u}_j+\Tilde{k}_j|^{p-1}\Tilde{u}_j\varphi_j^p \;dx\nonumber\\
    &\leq Cr_j^{sp}\fint_{B_j}|g|~|\Tilde{u}_j|^{p}\varphi_j^p \;dx+Cr_j^{sp}\Tilde{k}_j^{p-1}\fint_{B_j}|g|\Tilde{u}_j\varphi_j^p \;dx\nonumber\\
    &\leq Cr_j^{sp} \fint_{B_j}|g|~|\Tilde{u}_j|^{p}\varphi_j^p \;dx+Cr_j^{sp}\frac{\Tilde{k}_j^{p-1}}{w(B_j)}\Big(\int_{\{B_j:u\geq 2\Tilde{k}_j\}}|g|~\Tilde{u}_j\varphi_j^p \;dx+\int_{\{B_j:\Tilde{k}_j\leq u\leq 2\Tilde{k}_j\}}|g|~\Tilde{u}_j\varphi_j^p \;dx\Big)\nonumber\\
    &\leq Cr_j^{sp}\fint_{B_j}|g|~|\Tilde{u}_j|^{p}\varphi_j^p \;dx+Cr_j^{sp}\fint_{B_j}|g|~|\Tilde{u}_j|^{p}\varphi_j^p \;dx+ Cr_j^{sp}\frac{\Tilde{k}_j^p}{w(B_j)}\int_{B_j\cap \supp(\Tilde{u}_j\varphi_j)}|g|~\varphi_j^p \;dx\nonumber\\
    &\leq Cr_j^{sp}\fint_{B_j}|g|~|\Tilde{u}_j|^{p}\varphi_j^p \;dx+Cr_j^{sp}\frac{\Tilde{k}_j^p}{w(B_j)}\int_{B_j\cap \supp(\Tilde{u}_j\varphi_j)}|g|\;dx,
\end{align}
for some $C=C(p)>0$. Due to H\"{o}lder's inequality, interpolation inequality, (\ref{conditiong}) and $q>\kappa'$, we have
\begin{align}\label{T24}
   r_j^{sp}\fint_{B_j}|g|~|\Tilde{u}_j|^{p}\varphi_j^p \;dx &\leq r_j^{sp}\Big(\fint_{B_j}|\frac{g}{w}|^qw\;dx\Big)^\frac{1}{q}\Big(\fint_{B_j}|\Tilde{u}_j\varphi_j|^{pq'}w\;dx\Big)^\frac{1}{q'}\nonumber\\ 
   &\leq M\Big(\fint_{B_j}|\Tilde{u}_j\varphi_j|^{p}w\;dx\Big)^\theta \Big(\fint_{B_j}|\Tilde{u}_j\varphi_j|^{p\kappa}w\;dx\Big)^\frac{1-\theta}{\kappa}\nonumber\\
   &\leq \epsilon\Big(\fint_{B_j}|\Tilde{u}_j\varphi_j|^{p\kappa}w\;dx\Big)^\frac{1}{\kappa}+C(\epsilon,M,\theta)\Big(\fint_{B_j}|\Tilde{u}_j\varphi_j|^{p}w\;dx\Big)
\end{align}
where $\theta=\frac{q\kappa-\kappa-q}{q(\kappa-1)}\in (0,1)$ and $\epsilon>0$ is an arbitrary small number. Thanks to (\ref{T21}) and (\ref{conditiong}), we get
\begin{align}\label{T25}
   \frac{r_j^{sp}}{w(B_j)}\int_{B_j\cap \supp(\Tilde{u}_j\varphi_j)}|g| \;dx
    &\leq r_j^{sp}\Big(\fint_{B_j}|\frac{g}{w}|^q w\;dx\Big)^\frac{1}{q}\Big(\frac{w(\supp(\Tilde{u}_j\varphi_j) )}{w(B_j)}\Big)^{(1-\frac{1}{q})}\nonumber\\
    &\leq M\Big(\frac{2^{(j+2)}}{k}\Big)^{p(1-\frac{1}{q})}  \Big(\fint_{B_j}u_j^pw\;dx\Big)^{(1-\frac{1}{q})}
\end{align}
Combining (\ref{T24}) and (\ref{T25}), estimate (\ref{T23}) yields
\begin{align}\label{T26}
    r_j^{sp}I_4&\leq \epsilon\Big(\fint_{B_j}|\Tilde{u}_j\varphi_j|^{p\kappa}w\;dx\Big)^\frac{1}{\kappa}+C(\epsilon,M,\theta)\Big(\fint_{B_j}|\Tilde{u}_j\varphi_j|^{p}w\;dx\Big)\nonumber\\
    &+M 2^{(j+2)p(1-\frac{1}{q})}k^\frac{p}{q} \Big(\fint_{B_j}u_j^pw\;dx\Big)^{(1-\frac{1}{q})}.
\end{align}
Substituting estimates (\ref{T15}), \eqref{T19}, (\ref{T24}) and (\ref{T26}) into (\ref{T13}), we get
\begin{align}
    \Big(\fint_{B_{j}}|\varphi_j\Tilde{u}_{j}|^{\kappa p}w\;dx\Big)^\frac{1}{\kappa}&\leq C\Big[2^{j(p+sp+np)}\Big(1+\frac{\Tail^{p-1}(u_+;x_0,\frac{r}{2})}{k^{p-1}}\Big)\fint_{B_j}u_j^pw\;dx\nonumber\\
    &+C(\epsilon,p)r_j^{spp'}\Big(\frac{2^{j+2}}{k}\Big)^{p(1-\frac{1}{q})}\Big(\fint_{B_j}\Big|\frac{f}{w}\Big|^qw\;dx\Big)^\frac{p'}{q}\Big(\fint_{B_j}u_j^pw\;dx\Big)^{(1-\frac{1}{q})}\nonumber\\
    &+M 2^{(j+2)p(1-\frac{1}{q})}k^\frac{p}{q} \Big(\fint_{B_j}u_j^pw\;dx\Big)^{(1-\frac{1}{q})}+C(\epsilon,M,\theta)\Big(\fint_{B_j}|\Tilde{u}_j\varphi_j|^{p}w\;dx\Big)\Big]\nonumber\\
&+2C\epsilon\Big(\fint_{B_j}\Big|\Tilde{u}_j\varphi_j\Big|^{p\kappa}w\;dx\Big)^\frac{1}{\kappa},
\end{align}
for some $C=C(n,s,p,\lambda,\Lambda,[w]_p)$.
Choosing $\epsilon=\frac{1}{4C}$ and using $\Tilde{u}_j\leq u_j$, we deduce that
\begin{align}\label{T27}
    \Big(\fint_{B_{j}}|\varphi_j\Tilde{u}_{j}|^{\kappa p}w\;dx\Big)^\frac{1}{\kappa}&\leq C2^{j(p+sp+np)}\Big\{\Big(1+\frac{\Tail^{p-1}(u_+;x_0,\frac{r}{2})}{k^{p-1}}\Big)\fint_{B_j}u_j^pw\;dx\nonumber\\
    &+r_j^{spp'}\Big(\frac{1}{k}\Big)^{p(1-\frac{1}{q})}\Big(\fint_{B_j}\Big|\frac{f}{w}\Big|^qw\;dx\Big)^\frac{p'}{q}\Big(\fint_{B_j}u_j^pw\;dx\Big)^{(1-\frac{1}{q})}\nonumber\\
    &+k^\frac{p}{q} \Big(\fint_{B_j}u_j^pw\;dx\Big)^{(1-\frac{1}{q})}\Big\},
\end{align}
for some constant $C=C(n,p,s,q,\lambda,\Lambda,M,[w]_p)>0$. Use (\ref{T27}) in (\ref{T11}) to obtain
\begin{align*}
    \Big(\fint_{B_{j+1}}u_{j+1}^p w\;dx\Big)^\frac{1}{\kappa}&\leq C\frac{2^{j(2p+sp+np)}}{k^{p(1-\frac{1}{\kappa})}}\Bigg\{\Big(1+\frac{\Tail^{p-1}(u_+;x_0,\frac{r}{2})}{k^{p-1}}\Big)\fint_{B_j}u_j^pw\;dx\nonumber\\
    &+r_j^{spp'}\Big(\frac{1}{k}\Big)^{p(1-\frac{1}{q})}\Big(\fint_{B_j}\Big|\frac{f}{w}\Big|^qw\;dx\Big)^\frac{p'}{q}\Big(\fint_{B_j}u_j^pw\;dx\Big)^{(1-\frac{1}{q})}\nonumber\\
    &+k^\frac{p}{q} \Big(\fint_{B_j}u_j^pw\;dx\Big)^{(1-\frac{1}{q})}\Bigg\},
\end{align*}
for some constant $C=C(n,p,s,q,\lambda,\Lambda,M,[w]_p)>0$. 
For $\delta\in (0,1]$, we choose 
\begin{align}\label{K1}
    k\geq k_1:=\delta\Tail(u_+;x_0,\frac{r}{2})
\end{align}
and deduce
\begin{align}\label{T28}
    \Big(\fint_{B_{j+1}}u_{j+1}^p w\;dx\Big)^\frac{1}{\kappa}&\leq C\frac{2^{j(2p+sp+np)}}{k^{p(1-\frac{1}{\kappa})}}\Bigg\{\delta^{1-p}\fint_{B_j}u_j^pw\;dx\nonumber\\
    &+r_j^{spp'}\Big(\frac{1}{k}\Big)^{p(1-\frac{1}{q})}\Big(\fint_{B_j}\Big|\frac{f}{w}\Big|^qw\;dx\Big)^\frac{p'}{q}\Big(\fint_{B_j}u_j^pw\;dx\Big)^{(1-\frac{1}{q})}\nonumber\\
    &+k^\frac{p}{q} \Big(\fint_{B_j}u_j^pw\;dx\Big)^{(1-\frac{1}{q})}\Bigg\}.
\end{align}
We define a sequence $\{A_j\}_{j=0}^\infty$ such that $A_j=k^{-p}\fint_{B_j}u_j^pw\;dx$
and observe that 
\begin{align}\label{T29}
    A_j\leq k^{-p}\frac{w(B_0)}{w(B_j)}\fint_{B_0}u_0^pw\;dx&\leq k^{-p}\frac{w(B_r(x_0))}{w(B_\frac{r}{2}(x_0))}\fint_{B_r(x_0)}{u_+}^pw\;dx\nonumber\\
    &\leq C(n,p,[w]_p)k^{-p}\fint_{B_r(x_0)}{u_+}^pw\;dx.
\end{align}
We further choose 
\begin{align}\label{K2}
    k\geq k_2:=\Big(C(n,p,[w]_p)\fint_{B_r(x_0)}{(u_+)}^pw\;dx\Big)^\frac{1}{p}
\end{align}
to ensure that $A_j\leq 1$ for every $j\in\mathbb{N}\cup\{0\}$. Consequently, (\ref{T28}) reveals
\begin{align*}
    \Big(k^pA_{j+1}\Big)^\frac{1}{\kappa}&\leq C\frac{2^{j(2p+sp+np)}}{k^{p(1-\frac{1}{\kappa})}}\Bigg\{\delta^{1-p}k^pA_j+r_j^{spp'}\Big(\fint_{B_j}\Big|\frac{f}{w}\Big|^qw\;dx\Big)^\frac{p'}{q}A_j^{(1-\frac{1}{q})}+k^p A_j^{(1-\frac{1}{q})}\Big\}\nonumber\\
    &\leq C\frac{2^{j(2p+sp+np)}}{k^{p(1-\frac{1}{\kappa})}}\Big\{\delta^{1-p}k^p+r_j^{spp'}\Big(\fint_{B_j}\Big|\frac{f}{w}\Big|^qw\;dx\Big)^\frac{p'}{q}+k^p\Bigg\}A_j^{(1-\frac{1}{q})},
\end{align*}
which yields
\begin{align}
    A_{j+1}\leq \Big(C2^{j(2p+sp+np)}\Big)^\kappa\Bigg\{ \delta^{1-p}+\frac{r^{spp'}}{k^p}\Big(\fint_{B_r(x_0)}\Big|\frac{f}{w}\Big|^qw\;dx\Big)^\frac{p'}{q}+1 \Bigg\}^\kappa A_j^{\kappa(1-\frac{1}{q})},
\end{align}
where $C=C(n,p,s,q,\lambda,\Lambda,[w]_p,M)>0$. Here, we used property (\ref{comparingmeasure}), and the fact $r_j\leq r$. Whenever 
\begin{align}\label{K3}
    k\geq k_3:=r^{sp'}\Big(\fint_{B_r}\Big|\frac{f}{w}\Big|^qw\;dx\Big)^\frac{1}{q(p-1)},
\end{align}
we have
\begin{align}\label{T30}
     A_{j+1}\leq C2^{j(2p+sp+np)\kappa} \delta^{(1-p)\kappa} A_j^{\kappa(1-\frac{1}{q})},
\end{align}
for some constant $C=C(n,p,s,q,\lambda,\Lambda,[w]_p,M)>0$. Therefore, $\{A_j\}_{j=0}^{\infty}$ satisfies the assumption of Lemma \ref{seqconv} with $a=C\delta^{(1-p)\kappa},\;b=2^{(2p+sp+np)\kappa}>1$ and $\beta=\kappa(1-\frac{1}{q})-1>0$. Thus, $A_j\to 0$ as $j\to\infty$, whenever $$A_0=k^{-p}\fint_{B_r(x_0)}{u_+}^pw\;dx\leq (C\delta^{(1-p)\kappa})^{-\frac{1}{\beta}}2^{-\frac{(2p+sp+np)\kappa}{\beta^2}},$$
that is, 
\begin{align}\label{K4}
    k\geq k_4:=C^{\frac{1}{p\beta}} \delta^{\frac{-(p-1)}{p}\frac{q'\kappa}{\kappa-q'} }2^{\frac{(2p+sp+np)\kappa}{p\beta^2}}\Big(\fint_{B_r}{u_+}^pw\;dx\Big)^\frac{1}{p},
\end{align}
where $C=C(n,p,s,q,\lambda,\Lambda,[w]_p,M)>0$ is a constant. For $\nu>0$, we finally choose 
$k=k_1+k_2+k_3+k_4+\nu>0$, ensuring (\ref{K1}), (\ref{K2}), (\ref{K3}) and (\ref{K4}), and hence $A_j\to 0$ as $j\to\infty$. Consequently, $u\leq k_1+k_2+k_3+k_4+\nu$ in $B_\frac{r}{2}(x_0)$. Taking $\nu\to 0$, we obtain our desired result. 
\end{proof}

\subsection{H\"{o}lder Continuity}

\begin{proof}[Proof of Theorem \ref{HC}]
Since $u$ is a weak solution of (\ref{ME}) with $g=0$, by Lemma \ref{Subsolution} we conclude that $u_+$ and $u_-$ are weak subsolutions of 
\begin{align*}
    (-\De_{p,w})^su=|f|\text{ in }\Omega.
\end{align*}
Let $B_r(x_0)\Subset\Omega$. Due to Theorem \ref{localbdd} with $\delta=1$, there exists a constant $C=C(n,p,q,s,\lambda,\Lambda,[w]_p,M)>0$ such that $\sup_{B_\frac{r}{2}(x_0)}u_+$ and $\sup_{B_\frac{r}{2}(x_0)}u_-$ are bounded by the constant
\begin{align*}
    C\Big(\fint_{B_r(x_0)}|u|^pw\;dx\Big)^\frac{1}{p}+\mathrm{Tail}(u;x_0,\frac{r}{2})+r^{sp'}\Big(\fint_{B_r}\Big(\frac{|f|}{w}\Big)^qw\;dx\Big)^\frac{1}{q(p-1)}.
\end{align*}
Therefore, 
    \begin{align}\label{basecase}
        \mathrm{ osc }_{B_\frac{r}{2}(x_0)} u\leq \tau_0:=2\Big[C\Big(\fint_{B_r(x_0)}|u|^pw\;dx\Big)^\frac{1}{p}+\mathrm{Tail}(u;x_0,\frac{r}{2})+r^{sp'}\Big(\fint_{B_r}\Big(\frac{|f|}{w}\Big)^qw\;dx\Big)^\frac{1}{q(p-1)}\Big].
    \end{align}
For $i\in\N\cup\{0\}$, we define $r_i:=\eta^{i}\frac{r}{2}$ and $B_i:=B_{r_i}(x_0)$, where $0<\eta<\frac{1}{4}$ will be determined later. In order to conclude (\ref{Holder}), it suffices to show that 
\begin{align}\label{oscdecay}
    \osc_{B_i}u\leq \eta^{\alpha i}\tau_0\quad\mbox{for all }i\in\mathbb{N}\cup\{0\},
\end{align}
for some $\alpha\in(0,1)$ to be determined later. We shall prove this by induction. To this end, from (\ref{basecase}), we observe that (\ref{oscdecay}) holds for $i=0$. Let us assume that (\ref{oscdecay}) holds for $i=0,1,2,...,j$. We aim to show (\ref{oscdecay}) for $i=j+1$. To this end, we define $\tau_i=\eta^{\alpha i}\tau_0$, $m_i=\inf_{B_i}u$ and $M_i=\sup_{B_i}u$. Since $\eta\in (0,\frac{1}{4})$, we have $B_{2r_{j+1}}(x_0)\Subset B_j$ and the following dichotomy holds:
\begin{itemize}
    \item[(a)] $w(\{{B_{2r_{j+1}}(x_0)}:u-m_j\geq \frac{\tau_j}{2}\})\geq \frac{1}{2}w({B_{2r_{j+1}}(x_0)})$.
    \item[(b)] $w(\{{B_{2r_{j+1}}(x_0)}:\tau_j-(u-m_j)\geq \frac{\tau_j}{2}\})\geq \frac{1}{2}w({B_{2r_{j+1}}(x_0)})$.
\end{itemize}
We define $$u_j=\begin{cases}
    u-m_j&\mbox{ if (a) } \mbox{ holds},\\
    \tau_j-(u-m_j)&\mbox{ if (b) } \mbox{ holds, }
\end{cases}$$
which is nonnegative in $B_j$. Note that $u_j$ is a weak supersolution of 
\begin{align*}
    (-\Delta_{p,w})^sv=\mathcal{F}(x,v+m_j)\quad \mbox{if (a) } \mbox{holds},
\end{align*}
and 
\begin{align*}
    (-\Delta_{p,w})^sv=-\mathcal{F}(x,\tau_j+m_j-v)\quad \mbox{ if (b) } \mbox{ holds}.
\end{align*}
Applying Lemma \ref{expansionofpositivity} with $R=r_j,r=r_{j+1},\;k=\frac{\tau_j}{2},\tau=\frac{1}{2}$, there exists $\theta=\theta(n,p,q,s,\lambda,\Lambda,[w]_p,M)\in (0,\frac{1}{4})$ such that 
\begin{align}\label{inf}
    \inf_{B_{j+1}}u_j\geq \frac{\theta\tau_j}{2}-d
\end{align}
with $$d=\Big(\underbrace{\frac{r_{j+1}}{r_j}\Big)^{sp'}\Tail({(u_-)}_j;x_0,r_j)}_{d_1}+\underbrace{r_{j+1}^{sp'}\Big(\fint_{B_{2r_{j+1}}(x_0)}\Big(\frac{|f|}{w}\Big)^qw\;dx\Big)^\frac{1}{q(p-1)}}_{d_2}.$$
Note that $|u_j|\leq 2\tau_i$ in $B_i$ for $i=0,1,2,...,j$ and $|u_j|\leq |u|+3\tau_0$ in $\R^n\setminus B_0$. Using these facts together with Lemma \ref{intlem}, we deduce 
\begin{align}
    d_1^{p-1}&=\eta^{sp} \Tail^{p-1}({(u_-)}_j;x_0,r_j)=\eta^{sp} r_j^{sp}\int_{\R^n\setminus B_j}\frac{|{(u_-)}_j(x)|^{p-1}}{|x-x_0|^{sp}}\frac{w(x)}{w(B_{x,x_0})}\;dx\nonumber\\
    &\leq \eta^{sp} r_j^{sp}\Big(\int_{\R^n\setminus B_0}\frac{(|u(x)|+3\tau_0)^{p-1}}{|x-x_0|^{sp}}\frac{w(x)}{w(B_{x,x_0})}\;dx+\sum_{i=0}^{j-1}\int_{B_i\setminus B_{i+1}}\frac{|u_j(x)|^{p-1}}{|x-x_0|^{sp}}\frac{w(x)}{w(B_{x,x_0})}\;dx\Big)\nonumber\\
    &\leq C\eta^{sp} r_j^{sp}\Big(\int_{\R^n\setminus B_0}\frac{|u(x)|^{p-1}}{|x-x_0|^{sp}}\frac{w(x)}{w(B_{x,x_0})}\;dx+(3\tau_0)^{p-1} \int_{\R^n\setminus B_0}\frac{1}{|x-x_0|^{sp}}\frac{w(x)}{w(B_{x,x_0})}\;dx\nonumber\\
    &+\sum_{i=0}^{j-1}\int_{\R^n\setminus B_{i+1}}\frac{(2\tau_i)^{p-1}}{|x-x_0|^{sp}}\frac{w(x)}{w(B_{x,x_0})}\;dx\Big)\nonumber\\
    &\leq C\eta^{sp} r_j^{sp}\Big(\frac{\Tail^{p-1}(u;x_0,r_0)}{r_0^{sp}}+\frac{\tau_0^{p-1}}{r_0^{sp}}+\sum_{i=0}^{j-1}\frac{\tau_i^{p-1}}{r_{i+1}^{sp}}\Big),
\end{align}
where $C=C(n,p,[w]_p)>0$. Since $\tau_0>\Tail(u;x_0,r_0)$ and $r_1\leq r_0$, the above estimate reveals 
\begin{align}
    d_1^{p-1}\leq C\eta^{sp} r_j^{sp}\sum_{i=0}^{j-1}\frac{\tau_i^{p-1}}{r_{i+1}^{sp}}&=C\eta^{sp}\tau_j^{p-1}\sum_{i=0}^{j-1}\frac{(\frac{\tau_i}{\tau_j})^{p-1}}{(\frac{r_{i+1}}{r_j})^{sp}}=C\eta^{sp}\tau_j^{p-1}\sum_{i=0}^{j-1}\frac{\eta^{\alpha(p-1)(i-j)}}{\eta^{(i-j+1)sp}}\nonumber\\
    &=C\tau_j^{p-1}\sum_{i=0}^{j-1}\eta^{(\alpha (p-1)-sp)(i-j)}\leq C\tau_j^{p-1}\sum_{i=0}^{\infty}\eta^{(sp-\alpha (p-1))(i+1)}\nonumber\\
    &\leq C\eta^\frac{sp}{2}\tau_j^{p-1}\sum_{i=0}^{\infty}\eta^{\frac{spi}{2}}=\frac{C\eta^\frac{sp}{2}}{1-\eta^\frac{sp}{2}}\tau_j^{p-1},
\end{align}
for every $\alpha\in(0,\frac{sp}{2(p-1)})$. We choose $\eta>0$ such that 
\begin{align}\label{coneta1}
    \frac{C\eta^\frac{sp}{2}}{1-\eta^\frac{sp}{2}}\leq \Big(\frac{\theta}{8}\Big)^{p-1}.
\end{align}
Thus, we get $d_1\leq \frac{\theta \tau_j}{8}.$ Now, applying (\ref{comparingmeasure}), we estimate $d_2$ in the following way.
\begin{align}
    d_2^{p-1}=r_{j+1}^{sp}\Big(\fint_{B_{2r_{j+1}}(x_0)}\Big(\frac{|f|}{w}\Big)^qw\;dx\Big)^\frac{1}{q}&\leq \eta^{(j+1)sp}r^{sp}\Big(\frac{w(B_r(x_0))}{w(B_{2r_{j+1}}(x_0))}\fint_{B_r(x_0)}\Big(\frac{|f|}{w}\Big)^qw\;dx\Big)^\frac{1}{q}\nonumber\\
    &\leq C\eta^{(j+1)sp} \Big(\frac{|B_r(x_0)|}{|B_{2r_{j+1}}(x_0)|}\Big)^\frac{p}{q} r^{sp}\Big(\fint_{B_r(x_0)}\Big(\frac{|f|}{w}\Big)^qw\;dx\Big)^\frac{1}{q}\nonumber\\
    &\leq C\eta^{(j+1)p(s-\frac{n}{q})} r^{sp}\Big(\fint_{B_r(x_0)}\Big(\frac{|f|}{w}\Big)^qw\;dx\Big)^\frac{1}{q},
\end{align}
for some $C=C(n,p,[w]_p)>0$. As $\tau_0^{p-1}\geq r^{sp}\Big(\fint_{B_r(x_0)}\Big(\frac{|f|}{w}\Big)^qw\;dx\Big)^\frac{1}{q}$ and $q>\frac{n}{s}$, we have 
\begin{align}\label{d2}
    d_2^{p-1}\leq C\eta^{(j+1)p(s-\frac{n}{q})}\tau_0^{p-1}&\leq C\eta^{(j+1)p(s-\frac{n}{q})}\Big(\frac{\tau_0}{\tau_j}\Big)^{p-1}\tau_j^{p-1}\nonumber\\
    &\leq C\eta^{(j+1)p(s-\frac{n}{q})-\alpha j(p-1)}\tau_j^{p-1}\nonumber\\
    &\leq C\eta^{j\{p(s-\frac{n}{q})-\alpha(p-1)\}+p(s-\frac{n}{q})}\tau_j^{p-1}\nonumber\\
    &\leq C\eta^{p(s-\frac{n}{q})}\tau_j^{p-1}
\end{align}
for every $\alpha\in(0,\frac{p}{2(p-1)}(s-\frac{n}{q}))$. We further choose $\eta>0$ such that 
\begin{align}\label{coneta2}
    C\eta^{p(s-\frac{n}{q})}\leq \Big(\frac{\theta}{8}\Big)^{p-1}
\end{align}
and hence (\ref{d2}) yields $d_2\leq (\frac{\theta}{8})\tau_j$. Consequently, $d\leq d_1+d_2\leq (\frac{\theta}{8})\tau_j+(\frac{\theta}{8})\tau_j\leq (\frac{\theta}{4})\tau_j$. Using this lower bound of $d$, (\ref{inf}) leads to the conclusion that 
\begin{align}\label{inf1}
    \inf_{B_{j+1}}u_j\geq \frac{\theta\tau_j}{4}.
\end{align}
If (a) holds then $m_{j+1}-m_j\geq \frac{\theta\tau_j}{4}$. Consequently, $M_{j+1}-m_{j+1}\leq M_j-m_j+m_j-m_{j+1}\leq \tau_j-\frac{\theta\tau_j}{4}=(1-\frac{\theta}{4})\tau_j$.
Similarly, if (b) holds then $M_{j+1}-m_j\leq \tau_j-\frac{\theta\tau_j}{4}$ and hence $M_{j+1}-m_{j+1}\leq (1-\frac{\theta}{4})\tau_j$. Finally, we choose $\alpha\in (0,\frac{p}{2(p-1)}(s-\frac{n}{q}))$ such that $(1-\frac{\theta}{4})\leq \eta^\alpha$, provided $\eta>0$ satisfies (\ref{coneta1}) and (\ref{coneta2}). Thus, we get
\begin{align}
    \osc_{B_{j+1}}\leq \eta^\alpha\tau_j=\tau_{j+1}.
\end{align}
Hence, by induction, (\ref{oscdecay}) is satisfied.
\end{proof}

\subsection{Harnack Inequality}
\subsubsection{Preliminary version of weak Harnack inequality}
\begin{Lemma}\label{WHI0}
    Suppose that $0<s<1<p<\infty$; ${f}/{w},\;{g}/{w} \in L^q_{\mathrm{loc}}(\Omega,w)$ with $q>\frac{n}{s}$ and $g$ satisfies \eqref{conditiong}. Let $u$ be a supersolution of equation (\ref{ME}) such that $u\geq 0$ in $B_R(x_0)\Subset\Omega$. Then there exist constants $p_0>0$ and $C>0$, depending on $n,p,q,s,\lambda, \Lambda,M$ and $[w]_p$, such that
\begin{align}
    \Big(\fint_{B_r(x_0)}u^{p_0}w\;dx\Big)^\frac{1}{p_0}\leq C\Big(\inf_{B_r(x_0)}u+\Big(\frac{r}{R}\Big)^{sp'}\Tail(u_-;x_0,R)+r^{sp'}\Big(\fint_{B_{8r}(x_0)}\Big(\frac{|f|}{w}\Big)^qw\;dx\Big)^\frac{1}{q(p-1)}\Big),
\end{align}
for every $r\in(0,\frac{R}{16})$.
\end{Lemma}
\begin{proof}
We prove the result by using Cavalieri’s principle, {which ensures that 
\begin{align}\label{CP}
    \fint_{B_r(x_0)}u^{\Theta}w\;dx&=\Theta\int_0^\infty t^{\Theta-1}\frac{w(\{x\in B_r(x_0):u(x)>t\})}{w(B_r(x_0))}\;dt,
\end{align}
for any $\Theta>0$.}
To this end, we estimate the quantity
$$
\frac{w(\{x\in B_r(x_0):u(x)\geq t\})}{w(B_r(x_0))}
$$
for every $t>0$, for which we shall use the Krylov--Safonov covering lemma stated in Lemma \ref{covering}.\\
For $t>0$ and $i\in\mathbb{N}\cup\{0\}$, we define the following set:
    $$A^i_t:=\Big\{x\in B_r(x_0): u(x)>t\theta^i-\frac{d}{1-\theta}\Big\},$$
    where $\theta\in (0,\frac{1}{4})$ is the constant obtained in Lemma \ref{expansionofpositivity} with $\tau:=\frac{\epsilon}{[w]_p 6^{np}}$, where $\epsilon:=\frac{1}{2c_w}$ with $c_w$ being the doubling constant given in Lemma \ref{doubling}. Here,
$$
d:=\hat{c}\Big\{\Big(\frac{r}{R}\Big)^{sp'}\Tail(u_-;x_0,R)+r^{sp'}\Big(\fint_{B_{{8}r}(x_0)}\Big(\frac{|f|}{w}\Big)^qw\;dx\Big)^\frac{1}{q(p-1)}\Big\},
$$
where $\hat{c}$ will be determined below in \eqref{c}. Now, we will use Lemma \ref{covering} with $E=A_t^{i-1}$. It is clear that $A^{i-1}_t\subset A^{i}_t$ for every $i\in\mathbb{N}$. We claim that $$[A^{i-1}_t]_\epsilon\subset A^{i}_t,$$ {for every $i\in\mb{N}$,}
where
$$
[A^{i-1}_t]_\epsilon:=\cup_{0<\rho\leq \frac{2r}{3}}\Big\{B_r(x_0)\cap B_{3\rho}(x){, x\in B_r(x_0): w(A^{i-1}_t\cap B_{3\rho}(x))>\epsilon w(B_\rho(x))}\Big\}.
$$
{To this end, for $i\in\mb{N}$, let $y\in B_r(x_0)$ be such that $B_r(x_0)\cap B_{3\rho}(y)\subset [A_t^{i-1}]_{\epsilon},$ { for some $\rho\in(0,\frac{2r}{3}]$}. Then 
$$
w(A_t^{i-1}\cap B_{3\rho}(y))>\epsilon w(B_\rho(y)).
$$}
Using the above estimate along with (\ref{comparingmeasure}), we obtain
\begin{align*}
\frac{w(A^{i-1}_t\cap B_{6\rho}(y))}{w(B_{6\rho}(y))}&\geq\frac{w(A^{i-1}_t\cap B_{3\rho}(y))}{w(B_{6\rho}(y))}\nonumber\geq \frac{\epsilon\,w(B_{\rho}(y))}{w(B_{6\rho}(y))}\nonumber\geq \frac{\epsilon}{[w]_p6^{np}}:=\tau.
\end{align*}
{Taking into account $0<r<\frac{R}{16}$,\;$0<\rho\leq \frac{2r}{3}$ and $y\in B_r(x_0)$, we have $B_{3\rho}(y)\subset B_{12\rho}(y)\subset B_{\frac{R}{2}}(y)\subset B_R(x_0)$ and $B_{6\rho}(y)\subset B_{8r}(x_0)$. Since $3\rho<\frac{R}{8}$ and $u\geq 0$ in $B_\frac{R}{2}(y)\Subset\Omega$,} applying Lemma \ref{expansionofpositivity}{ with $r=3\rho$, $R=\frac{R}{2}$, $k=t\theta^{i-1}-\frac{d}{1-\theta}$ and $\tau=\frac{\epsilon}{[w]_p 6^{np}}$}, we have 
\begin{align}\label{inf2}
    \inf_{B_{3\rho}(y)}\geq \theta\Big(t\,\theta^{i-1}-\frac{d}{1-\theta}\Big)-d',
\end{align}
where 
$$
d'=\Big(\frac{6\rho }{R}\Big)^{sp'}\Tail\Big(u_-;y,\frac{R}{2}\Big)+(3\rho)^{sp'}\Big(\fint_{B_{6\rho}(y)}\Big(\frac{|f|}{w}\Big)^qw\;dx\Big)^\frac{1}{q(p-1)}.
$$
Since $B_{\frac{R}{2}}(y)\subset B_R(x_0)$, $B_{6\rho}(y)\subset B_{8r}(x_0)$ and $0<\rho\leq \frac{2r}{3}$, utilizing (\ref{comparingmeasure}) and $q>\frac{n}{s}$, we deduce that
\begin{align}\label{d'}
    d'&\leq C\Big\{ \big(\frac{r}{R}\big)^{sp'}\Tail(u_-;x_0,R)+\rho^{sp'}\Big(\frac{w(B_{8r}(x_0))}{w(B_{6\rho}(y))}\Big)^\frac{1}{q(p-1)}\Big(\fint_{B_{8r}(x_0)}\Big(\frac{|f|}{w}\Big)^qw\;dx\Big)^\frac{1}{q(p-1)}\Big\}\nonumber\\
    &\leq C\Big\{\big(\frac{r}{R}\big)^{sp'}\Tail(u_-;x_0,R)+\rho^{sp'}\Big(\frac{r}{\rho}\Big)^\frac{np}{q(p-1)}\Big(\fint_{B_{8r}(x_0)}\Big(\frac{f}{w}\Big)^qw\;dx\Big)^\frac{1}{q(p-1)}\Big\}\nonumber\\
    &\leq C\Big\{\big(\frac{r}{R}\big)^{sp'}\Tail(u_-;x_0,R)+\rho^{(s-\frac{n}{q})\frac{p}{p-1}}r^\frac{np}{q(p-1)}\Big(\fint_{B_{8r}(x_0)}\Big(\frac{|f|}{w}\Big)^qw\;dx\Big)^\frac{1}{q(p-1)}\Big\}\nonumber\\
    &\leq C\Big\{\big(\frac{r}{R}\big)^{sp'}\Tail(u_-;x_0,R)+r^{sp'}\Big(\fint_{B_{8r}(x_0)}\Big(\frac{|f|}{w}\Big)^qw\;dx\Big)^\frac{1}{q(p-1)}\Big\},
\end{align}
for some constant $C=C(n,p,q,[w]_p)>0$. Now, we choose 
\begin{equation}\label{c}
\hat{c}=2C,
\end{equation}
where $C$ is given in \eqref{d'} above. Hence, we have $d'<d$. Thus, (\ref{inf2}) leads to the conclusion that 
\begin{align}
    \inf_{B_{3\rho}(y)}\,u>t\,\theta^{i}-\frac{d}{1-\theta},
\end{align}
Consequently, $[A^{i-1}_t]_\epsilon\subset A^i_t$. By Lemma \ref{covering}, we conclude that for each $i\in\mathbb{N}$ and every $t>0$, either $A^i_t=B_r(x_0)$ or $w(A^i_t)\geq \frac{1}{c_w\epsilon}w(A^{i-1}_t)=2w({A}^{i-1}_t)$.

Now we claim that if 
\begin{equation}\label{m}
w(A^0_t)>2^{-m}w(B_r(x_0)),
\end{equation}
holds for some $m\in\mathbb{N}$, then $A^m_t=B_r(x_0)$ and therefore
\begin{equation}\label{m1}
u(x)>t\theta^m-\frac{d}{1-\theta}\text{ in }B_r(x_0).
\end{equation}
To this end, we observe that if $A^i_t=B_r(x_0)$, for some $i\in\{1,2,...,m-1\}$, then $B_r(x_0)=A^{i}_t\subset A^m_t\subset B_r(x_0)$, which in turn gives $A_t^m=B_r(x_0)$. Otherwise, if {$w(A^i_t)\geq 2w(A^{i-1}_t)$} for some $i\in\{1,2,...,m-1\}$, then using the presumed estimate \eqref{m}, we observe that 
$$
w(A^{m}_t)\geq 2w(A^{m-1}_t)\geq...\geq 2^{m}w(A^0_t)>w(B_r(x_0)),
$$
which gives $A_t^m=B_r(x_0)$. Thus, our claim is proved. Our next claim is that for every $t>0$, 
\begin{align}\label{WH1}
    \frac{w(\{x\in B_r(x_0):u(x)>t\})}{w(B_r(x_0))}\leq\frac{w({A}^0_t)}{w(B_r(x_0))}\leq \Big(\frac{1}{\theta t}\Big(\inf_{B_r(x_0)} u+\frac{d}{1-\theta}\Big)\Big)^\beta,
\end{align}
with $\beta=\mathrm{log}_\theta(\frac{1}{2})$.
If $w(A^0_t)=0$, the above conclusion \eqref{WH1} follows immediately. Suppose $w(A^0_t)>0$, then we choose the smallest $m\in\mathbb{N}$ such that \eqref{m} holds, that is 
$$
2^{-m+1}\geq\frac{w(A^0_t)}{w(B_r(x_0))}>2^{-m}.
$$ Therefore, by the claim \eqref{m1}, it follows that
\begin{align*}
    \inf_{B_r(x_0)}u\geq t\theta\Big(\frac{w(A^0_t)}{w(B_r(x_0))}\Big)^\frac{1}{\beta}-\frac{d}{1-\theta},
\end{align*}
which proves \eqref{WH1}. We set $p_0=\frac{\beta}{2}>0$, and {for a given $\mu>0$}, we define $a=\inf_{B_r(x_0)} u+\frac{d}{1-\theta}+{\mu}$. {Using (\ref{CP}),} we obtain
\begin{align}\label{WH2}
   \fint_{B_r(x_0)}u^{p_0}w\;dx&=p_0\int_0^\infty t^{p_0-1}\frac{w(\{x\in B_r(x_0):u(x)>t\})}{w(B_r(x_0))}\;dt\nonumber\\
   &\leq p_0\int_0^at^{p_0-1}\;dt+p_0\Big(\frac{a}{\theta}\Big)^\beta\int_a^\infty t^{p_0-1-\beta}\;dt\nonumber\\
   &=a^{p_0}(1+\theta^{-2p_0})\leq 2a^{p_0}\theta^{-2p_0},
\end{align}
where we have used \eqref{WH1}. Therefore, {letting $\mu\to 0$} in \eqref{WH2} yields
\begin{align*}
    \Big(\fint_{B_r(x_0)}u^{p_0}w\;dx\Big)^\frac{1}{p_0}&\leq C\big(\inf_{B_r(x_0)} u+d\big),
\end{align*}    
for some constant $C=C(n,p,s,q,\kappa,\Lambda,[w]_p,M)>0$. The proof is thereby completed.
\end{proof}

\subsubsection{Harnack Inequality}
\begin{proof}[Proof of Theorem \ref{HI}]
     Since $u$ is a weak solution of (\ref{ME}), it is a weak subsolution as well as a weak supersolution of (\ref{ME}). Applying Theorem \ref{localbdd} and Lemma \ref{Tailestimate}, we can conclude that there exists $C=C(n,p,q,s,M,\lambda,\Lambda,[w]_p)>0$ such that for every $0<\rho<r$,
\begin{align}
    \sup_{B_\frac{\rho}{2}(x_0)}u\leq &C\delta^{-\frac{p-1}{p}\frac{\kappa q'}{\kappa-q'}}\Big(\fint_{B_\rho(x_0)}u^pw\;dx\Big)^\frac{1}{p}+\delta \mathrm{Tail}(u_+;x_0,\frac{\rho}{2})\nonumber\\
    &+\rho^{sp'}\Big(\fint_{B_\rho(x_0)}\Big(\frac{|f|}{w}\Big)^qw\;dx\Big)^\frac{1}{q(p-1)}\nonumber\\
    &\leq C\delta^{-\frac{p-1}{p}\frac{\kappa q'}{\kappa-q'}}\Big(\fint_{B_\rho(x_0)}u^pw\;dx\Big)^\frac{1}{p}
    +\rho^{sp'}\Big(\fint_{B_\rho(x_0)}\Big(\frac{|f|}{w}\Big)^qw\;dx\Big)^\frac{1}{q(p-1)}\nonumber\\
    &+C\delta \Big(\sup_{B_\frac{\rho}{2}(x_0)}u+(\frac{\rho}{R})^{sp'}\Tail(u_-;x_0,R)+\rho^{sp'}\Big(\fint_{B_\rho(x_0)}\Big(\frac{|f|}{w}\Big)^qw\;dx\Big)^\frac{1}{q(p-1)}\Big),
\end{align}
for every $\delta\in(0,1]$. We take $\frac{1}{2}\leq \sigma_1<\sigma_2\leq 1$ and $\rho=(\sigma_2-\sigma_1)r$. For $y\in B_{\sigma_1 r}(x_0)$, taking (\ref{comparingmeasure}) and $u\geq 0$ in $B_R(x_0)$ into account, we have 
\begin{align}
    \sup_{B_\frac{\rho}{2}(y)}u&\leq C\delta^{-\frac{p-1}{p}\frac{\kappa q'}{\kappa-q'}}\Big(\fint_{B_\rho(y)}u^pw\;dx\Big)^\frac{1}{p}
    +(C\delta+1)\rho^{sp'}\Big(\fint_{B_\rho(y)}\Big(\frac{|f|}{w}\Big)^qw\;dx\Big)^\frac{1}{q(p-1)}\nonumber\\
    &+C\delta \Big(\sup_{B_\frac{\rho}{2}(y)}u+(\frac{\rho}{R})^{sp'}\Tail(u_-;x_0,R)\Big)\nonumber\\
    &\leq C\delta^{-\frac{p-1}{p}\frac{\kappa q'}{\kappa-q'}}\frac{1}{(\sigma_2-\sigma_1)^n}\Big(\fint_{B_{\sigma_2r}(x_0)}u^pw\;dx\Big)^\frac{1}{p}\nonumber\\
    &+(C\delta+1)\frac{\rho^{sp'}}{(\sigma_2-\sigma_1)^\frac{np}{q(p-1)}}\Big(\fint_{B_r(x_0)}\Big(\frac{|f|}{w}\Big)^qw\;dx\Big)^\frac{1}{q(p-1)}\nonumber\\
    &+C\delta \Big(\sup_{B_\frac{\rho}{2}(y)}u+(\frac{\rho}{R})^{sp'}\Tail(u_-;x_0,R)\Big).
\end{align}
By a covering argument, we deduce
\begin{align}\label{coveringargment}
    \sup_{B_{\sigma_1r}(x_0)}u&\leq C\delta^{-\frac{p-1}{p}\frac{\kappa q'}{\kappa-q'}}\frac{1}{(\sigma_2-\sigma_1)^n}\Big(\fint_{B_{\sigma_2r}(x_0)}u^pw\;dx\Big)^\frac{1}{p}\nonumber\\
    &+(C\delta+1)r^{sp'}(\sigma_2-\sigma_1)^{(s-\frac{n}{q})\frac{p}{(p-1)}}\Big(\fint_{B_r(x_0)}\Big(\frac{|f|}{w}\Big)^qw\;dx\Big)^\frac{1}{q(p-1)}\nonumber\\
    &+C\delta \Big(\sup_{B_{\sigma_2r}(x_0)}u+\Big(\frac{r}{R}\Big)^{sp'}\Tail(u_-;x_0,R)\Big)\nonumber\\
    &\leq C\delta^{-\frac{p-1}{p}\frac{\kappa q'}{\kappa-q'}}\frac{1}{(\sigma_2-\sigma_1)^n}\Big(\fint_{B_{\sigma_2r}(x_0)}u^pw\;dx\Big)^\frac{1}{p}\nonumber\\
    &+(C\delta+1)r^{sp'}\Big(\fint_{B_r(x_0)}\Big(\frac{|f|}{w}\Big)^qw\;dx\Big)^\frac{1}{q(p-1)}\nonumber\\
    &+C\delta \Big(\sup_{B_{\sigma_2r}(x_0)}u+\Big(\frac{r}{R}\Big)^{sp'}\Tail(u_-;x_0,R)\Big),
\end{align}
where $q>\frac{n}{s}$ has been used. For $0<t<p$, choosing $\delta=\frac{1}{4C}$, and using Young's inequality, (\ref{coveringargment}) yields
\begin{align}\label{Har1}
    \sup_{B_{\sigma_1r}(x_0)}u&\leq \frac{1}{2}\sup_{B_{\sigma_2 r}(x_0)} u+\frac{C}{(\sigma_2-\sigma_1)^\frac{np}{t}}\Big(\fint_{B_{\sigma_2r}(x_0)}u^tw\;dx\Big)^\frac{1}{t}\nonumber\\
    &+Cr^{sp'}\Big(\fint_{B_r(x_0)}\Big(\frac{|f|}{w}\Big)^qw\;dx\Big)^\frac{1}{q(p-1)}+C\Big(\frac{r}{R}\Big)^{sp'}\Tail(u_-;x_0,R),
\end{align}
for some constant $C=C(n,p,q,s,t,\lambda,\Lambda,M,[w]_p)>0.$ Moreover, using H\"{o}lder's inequality one can easily obtain (\ref{Har1}) from (\ref{coveringargment}) for $t\geq p$. Thus, (\ref{Har1}) is valid for every $t>0$. Due to Lemma \ref{iterativelem}, we get
\begin{align}
     \sup_{B_{\frac{r}{2}}(x_0)}u&\leq C\Big[\Big(\fint_{B_{r}(x_0)}u^tw\;dx\Big)^\frac{1}{t}+\Big(\frac{r}{R}\Big)^{sp'}\Tail(u_-;x_0,R)+r^{sp'}\Big(\fint_{B_r(x_0)}\Big(\frac{|f|}{w}\Big)^qw\;dx\Big)^\frac{1}{q(p-1)}\Big],
\end{align}
for some constant $C=C(n,p,q,s,t,\lambda,\Lambda,M,[w]_p)>0.$ In particular, we choose $t=p_0$, and apply Lemma \ref{WHI0} to obtain 
\begin{align*}
    \sup_{B_{\frac{r}{2}}(x_0)}u\leq C\Bigg\{\inf_{B_r(x_0)}u+\Big\{\frac{r}{R}\Big)^{sp'}\Tail(u_-;x_0,R)+r^{sp'}\Big(\fint_{B_{8r}(x_0)}\Big(\frac{|f|}{w}\Big)^qw\;dx\Big)^\frac{1}{q(p-1)}\Bigg\},
\end{align*}
for some constant $C=C(n,p,q,s,\lambda,\Lambda,M,[w]_p)>0$.
\end{proof}

\subsubsection{Weak Harnack Inequality}
\begin{proof}[Proof of Theorem \ref{WHI}]
    We begin with the observation that for $0<l\leq p_0$, H\"{o}lder's inequality together with Lemma \ref{WHI0} yields the estimate (\ref{FWH}). Thus, it suffices to prove (\ref{FWH}) for $p_0<l<\kappa(p-1)$. In this regard, our objective is to obtain a reverse H\"{o}lder estimate by using Moser's iteration technique. To this end, we assume $\frac{1}{2}\leq \tau_1\leq \tau_2\leq \frac{3}{4}$, $\Tilde{\tau}=\frac{\tau_1+\tau_2}{2}$ and $\varphi\in C_c^\infty(B_{\Tilde{\tau}r}(x_0))$ is a nonnegative function such that $0\leq \varphi\leq 1$, $|\nabla\varphi|\leq \frac{8}{(\tau_2-\tau_1)r}$ in $B_{\Tilde{\tau}r}(x_0)$, $\varphi\equiv 1$ in $B_{\tau_1r}(x_0)$. For $t>0$ and $1<\eta<p$, using Lemma \ref{EWH}, we get
    \begin{align}\label{SB2}
       \fint_{B_{\tau_2r}(x_0)}\int_{B_{\tau_2r}(x_0)}\frac{|\varphi v(x)-\varphi v(y)|^p}{|x-y|^{sp}}\frac{w(x)w(y)}{w(B_{x,y})}\;dx\;dy\leq C(I_1+I_2+I_3+I_4),
    \end{align}
for some constant $C=C(n,p,\lambda,\Lambda,[w]_p)>0$. Here $v=(u+t)^\frac{p-\eta}{p}$ and 
$$I_1:=\frac{(p-\eta)^p}{(\eta-1)^p}\fint_{B_{\tau_2r}(x_0)}\int_{B_{\tau_2r}(x_0)} \frac{\max\{v(x),v(y)\}^p|\varphi(x)- \varphi(y)|^p}{|x-y|^{sp}}\frac{w(x)w(y)}{w(B_{x,y})}\;dx\;dy,$$
\begin{align*}
    I_2:=&\frac{(p-\eta)^p}{(\eta-1)}\Big(\sup_{x\in\supp\,\varphi}\int_{\R^n\setminus B_{\tau_2r}(x_0)}\frac{1}{|x-y|^{sp}}\frac{w(y)}{w(B_{x,y})}\;dy\nonumber\\
    &+t^{1-p}R^{-p}\Tail(u_-;x_0,R)\Big)\fint_{B_{\tau_2r}(x_0)}\varphi^pv^pw\;dx,
\end{align*}
$$I_3:=\fint_{B_{{\tau_2r}}(x_0)}gu^{p-1}\varphi^p(u+t)^{1-\eta}\;dx,\quad\mbox{ and }\quad I_4:=\fint_{B_{\tau_2r}(x_0)}|f|\varphi^p(u+t)^{1-\eta}\;dx.$$
Now we estimate each of the terms $I_i$. To this end, we suppose $1+\epsilon\leq\eta<p$. \\
\textbf{Estimate of $I_1$:}
Due to property (\ref{kernal}) and Lemma \ref{intlem}, we obtain
\begin{align}\label{SB11}
    I_1=&C\fint_{B_{\tau_2r}(x_0)}\int_{B_{\tau_2 r}(x_0)} \frac{v^p(y)~\|\nabla\varphi\|_{L^\infty(B_{r})}^p|x-y|^p}{|x-y|^{sp}}\frac{w(x)w(y)}{w(B_{x,y})}\;dx\;dy\nonumber\\
    &\leq \frac{C}{(\tau_2-\tau_1)^p r^{sp}}\fint_{B_{\tau_2 r}(x_0)}v^p(y)w(y)\;dy,
\end{align}
for some $C=C(n,p,s,\epsilon,[w]_p)>0$. \\
\textbf{Estimate of $I_2$:}
In order to estimate $I_2$, we observe that for $x\in B_{\Tilde{\tau} r}(x_0),\;y\in B_{\tau_2 r}(x_0)$,
$$\frac{|y-x_0|}{|y-x|}\leq 1+\frac{|x-x_0|}{|y-x|}\leq 1+\frac{\tau_2+\tau_1}{\tau_2-\tau_1}\leq \frac{2}{(\tau_2-\tau_1)}.$$
Moreover $B_{x,y}\cup B_{y,x_0}\subset B_{2|y-x_0|}(x_0)$. Thanks to (\ref{comparingmeasure}), we have
\begin{align}
    \frac{w(B_{y,x_0})}{w(B_{x,y})}\leq \frac{w(B_{y,x_0})}{w(B_{2|y-x_0|}(x_0))}\frac{{w(B_{2|y-x_0|}(x_0))}}{w(B_{x,y})}&\leq C\Big(\frac{|B_{y,x_0}|}{|B_{2|y-x_0|}(x_0)|}\Big)^\sigma\Big(\frac{{w(B_{2|y-x_0|}(x_0))}}{w(B_{x,y})}\Big)^p\nonumber\\
    &\leq C\Big(\frac{|y-x_0|}{|x-y|}\Big)^{np}\leq \frac{C}{(\tau_2-\tau_1)^{np}},
\end{align}
for some $C=C(n,p,[w]_p)>0$. Taking these two estimates into account, we obtain
\begin{align}\label{SB4}
    I_2&\leq C\Big(\sup_{x\in B_{\Tilde{\tau}r}(x_0)}\int_{\R^n\setminus B_{\tau_2r}(x_0)}\frac{1}{|x-y|^{sp}}\frac{w(y)}{w(B_{x,y})}\;dy\nonumber\\
    &+t^{1-p}R^{-sp}\Tail^{p-1}(u_-;x_0,R)\Big)\fint_{B_{\tau_2r}(x_0)}\varphi^pv^pw\;dx\nonumber\\
    &\leq \frac{C}{(\tau_2-\tau_1)^{sp+np}}\Big(\int_{\R^n\setminus B_{\tau_2r}(x_0)}\frac{1}{|x_0-y|^{sp}}\frac{w(y)}{w(B_{x_0,y})}\;dy\nonumber\\
    &+t^{1-p}R^{-sp}\Tail^{p-1}(u_-;x_0,R)\Big)\fint_{B_{\tau_2r}(x_0)}\varphi^pv^pw\;dx\nonumber\\
    &\leq \frac{C}{\tau_2^{sp}(\tau_2-\tau_1)^{np+sp}r^{sp}}\Big(1+t^{1-p}\Big(\frac{r}{R}\Big)^{sp}\Tail^{p-1}(u_-;x_0,R)\Big)\fint_{B_{\tau_2r}(x_0)}\varphi^pv^pw\;dx,
\end{align}
where $C=C(n,p,s,\epsilon,[w]_p)>0$ is a constant. For $\xi>0$, we choose 
\begin{align}\label{SB8}
    t\geq \Big(\frac{r}{R}\Big)^{sp'}\Tail(u_-;x_0,R)+\xi>0
\end{align}
to ensure
\begin{align}\label{SB12}
    I_2\leq \frac{C}{r^{sp}(\tau_2-\tau_1)^{np+sp}}\fint_{B_{\tau_2r}(x_0)}v^pw\;dx,
\end{align}
where $C=C(n,p,s,\epsilon,[w]_p)>0$.\\
\textbf{Estimate of $I_3$:}
Applying H\"{older's} inequality and interpolation inequality along with (\ref{conditiong}), we deduce1
    \begin{align*}
        r^{sp}I_3&\leq r^{sp}\fint_{B_{{\tau_2r}}(x_0)}|g|u^{p-1}\varphi^p(u+t)^{1-\eta}\;dx\leq r^p\fint_{B_{{\tau_2r}}(x_0)}|g|\varphi^pv^pdx\nonumber\\
        &\leq r^{sp}\Big(\fint_{B_{{\tau_2r}}(x_0)}|\frac{g}{w}|^q~w\;dx\Big)^\frac{1}{q}\Big(\fint_{B_{{\tau_2r}}(x_0)}|\varphi v|^{pq'}w\;dx\Big)^\frac{p}{pq'}\nonumber\\
        &\leq M\Big(\fint_{B_{\tau_2r}(x_0)}|\varphi v|^{p}~w\;dx\Big)^{(1-\theta)} \Big(\fint_{B_{\tau_2r}(x_0)}|\varphi v|^{p\kappa}~w\;dx\Big)^{\frac{\theta}{\kappa}},
    \end{align*}
    where $\theta=\frac{k'}{q}\in (0,1)$. By using Young's inequality, we get
    \begin{align}\label{SB1}
        r^{sp}I_4\leq \gamma \Big(\fint_{B_{\tau_2r}(x_0)}|\varphi v|^{p\kappa}~w\;dx\Big)^{\frac{1}{\kappa}}+C(\gamma,n,p,q,M)\fint_{B_{\tau_2r}(x_0)}|\varphi v|^{p}~w\;dx,
    \end{align}
for every $\gamma>0$ (to be determined later).\\
\textbf{Estimate of $I_4$:} Assume that
\begin{align}\label{SB9}
    t>r^{sp'}\Big(\fint_{B_{8r}(x_0)}\Big(\frac{|f|}{w}\Big)^qw\;dx\Big)^\frac{1}{q(p-1)}.
\end{align}
Proceeding as in (\ref{SB1}), we deduce 
\begin{align}\label{SB5}
    r^{sp}I_4&\leq r^{sp}\fint_{B_{\tau_2r}(x_0)}|f|\varphi^p(u+t)^{1-\eta}\;dx\leq r^pt^{1-p}\fint_{B_{\tau_2r}(x_0)}|f|\varphi^pv^p\;dx\nonumber\\
    &\leq t^{1-p}r^{sp}\Big(\fint_{B_{{\tau_2r}}(x_0)}\Big(\frac{|f|}{w}\Big)^q~w\;dx\Big)^\frac{1}{q}\Big(\fint_{B_{{\tau_2r}}(x_0)}|\varphi v|^{pq'}w\;dx\Big)^\frac{p}{pq'}\leq C\Big(\int_{B_{{\tau_2r}}(x_0)}|\varphi v|^{pq'}w\;dx\Big)^\frac{p}{pq'}\nonumber\\
    &\leq \gamma \Big(\fint_{B_{\tau_2r}(x_0)}|\varphi v|^{p\kappa}~w\;dx\Big)^{\frac{1}{\kappa}}+C(\gamma,n,p,q)\fint_{B_{\tau_2r}(x_0)}|\varphi v|^{p}~w\;dx,,
\end{align}
for every $\gamma>0$. Substituting \eqref{SB11}, \eqref{SB12}, \eqref{SB1}(\ref{SB5}) into (\ref{SB2}) we derive
\begin{align}\label{RR1}
     \fint_{B_{\tau_2r}(x_0)}\int_{B_{\tau_2r}(x_0)}&\frac{|\varphi v(x)-\varphi v(y)|^p}{|x-y|^{sp}}\frac{w(x)w(y)}{w(B_{x,y})}\;dx\;dy\leq C(I_1+I_2+I_3+I_4+I_5)\nonumber\\
     &\leq \frac{C_1}{r^{sp}(\tau_2-\tau_1)^{np+sp}}\fint_{B_{\tau_2r}(x_0)}v^pw~\;dx+\frac{2C_2\gamma}{r^{sp}}\Big(\fint_{B_{\tau_2r}(x_0)}|\varphi v|^{p\kappa}~w\;dx\Big)^{\frac{1}{\kappa}},
\end{align}
where $C_1=C_1(n,s,p,q,\lambda,\Lambda,\epsilon,\gamma,[w]_p,M)>0$ and $C_2=C_2(n,s,p,q,\lambda,\Lambda,\epsilon,[w]_p,M)>0$ are constants. Utilizing \eqref{RR1} and Theorem \ref{SPI}, we obtain
\begin{align}\label{SB6}
    \Big(\fint_{B_{\tau_2r}(x_0)}|\varphi v|^{p\kappa}~w\;dx\Big)^{\frac{1}{\kappa}}&\leq C\Big(\fint_{B_{\tau_2r}(x_0)}|\varphi v-(\varphi v)_{B_{\tau_2r}(x_0)}|^{\kappa p}w\;dx\Big)^\frac{1}{\kappa}+C\fint_{B_{\tau_2r}(x_0)}|\varphi v|^pw\;dx\nonumber\\
    &\leq Cr^{sp}\fint_{B_{\tau_2r}(x_0)}\int_{B_{\tau_2r}(x_0)}\frac{|\varphi v(x)-\varphi v(y)|^p}{|x-y|^{sp}}\frac{w(x)w(y)}{w(B_{x,y})}\;dx\;dy\nonumber\\
    &+C\fint_{B_{\tau_2r}(x_0)}|\varphi v|^pw\;dx\nonumber\\
     &\leq \frac{C_1}{(\tau_2-\tau_1)^{np+sp}}\fint_{B_{\tau_2r}(x_0)}v^pw~\;dx+2C_2\gamma\Big(\fint_{B_{\tau_2r}(x_0)}|\varphi v|^{p\kappa}~w\;dx\Big)^{\frac{1}{\kappa}},
\end{align}
where $C_1=C_1(n,s,p,q,\lambda,\Lambda,\epsilon,\gamma,[w]_p,M)>0$ and $C_2=C_2(n,s,p,q,\lambda,\Lambda,\epsilon,[w]_p,M)>0$ are constants.
Putting $2C\gamma=\frac{1}{2}$ into (\ref{SB6}), we deduce
\begin{align*}
    \Big(\fint_{B_{\tau_2r}(x_0)}|\varphi v|^{p\kappa}~w\;dx\Big)^{\frac{1}{\kappa}}\leq \frac{C}{(\tau_2-\tau_1)^{np+sp}}\fint_{B_{\tau_2r}(x_0)}v^pw~\;dx,
\end{align*}
which yields
\begin{align*}
    \Big(\fint_{B_{\tau_1r}(x_0)}|v|^{p\kappa}w\;dx\Big)^\frac{1}{\kappa}\leq \Big(\fint_{B_{\tau_2r}(x_0)}|\varphi v|^{p\kappa}w\;dx\Big)^\frac{1}{\kappa} \leq \frac{C}{(\tau_2-\tau_1)^{np+sp}}\fint_{B_{\tau_2r}(x_0)}v^pw~\;dx,
\end{align*}
for some constant $C=C(n,p,q,s,\epsilon,\lambda,\Lambda,M,[w]_p)>0$. Here we used the fact that $\varphi\equiv1$ in $B_{\tau_1r}(x_0)$. We choose 
\begin{align}\label{SB13}
    t=\Big(\frac{r}{R}\Big)^{sp'}\Tail(u;x_0,R)+r^{sp'}\Big(\int_{B_{8r}(x_0)}\Big(\frac{|f|}{w}\Big)^qw\;dx\Big)^\frac{1}{q(p-1)}+\xi
\end{align}
to ensure (\ref{SB8}) and (\ref{SB9}), where $\xi>0$. Set $\Tilde{u}=u+t$ to obtain
\begin{align}\label{SB7}
    \Big(\fint_{B_{\tau_1r}(x_0)}|\Tilde{u}|^{(p-\eta)\kappa}w\;dx\Big)^\frac{1}{(p-\eta)\kappa}\leq \Big(\frac{C}{(\tau_2-\tau_1)^{np+sp}}\Big)^\frac{1}{p-\eta}\Big(\fint_{B_{\tau_2r}(x_0)}\Tilde{u}^{p-\eta}w~\;dx\Big)^\frac{1}{p-\eta},
\end{align}
where $C=C(n,p,q,s,\epsilon,M,\lambda,\Lambda,[w]_p)>0$ is a constant, provided $1+\epsilon\leq \eta<p$. Now we are ready to define an iteration scheme. To this end, for $0<p_0<l<\kappa(p-1)$, we assume that $m\in\mathbb{Z}^+$ is such that $p_0\kappa^{m-1}<l\leq p_0\kappa^m$. Denote $\rho:=\frac{l}{\kappa^m}$ and $\eta_i:=p-\kappa^i\rho\in (1,p)$, $i=0,1,2,...,m$. It is clear that for $i=0,1,2,....,m-1$, $\eta_i\geq 1+\epsilon$ with $\epsilon=p-1-\frac{l}{k}>0$. Let $r_i=\tau_ir$ with $\tau_i=\frac{3}{4}-\frac{1}{4}\Big(\frac{1-2^{-i}}{1-2^{-m}}\Big)$.
Thus, $\tau_i-\tau_{i+1}=\frac{1}{4}\Big(\frac{1-2^{-i-1}}{1-2^{-m}}\Big)-\frac{1}{4}\Big(\frac{1-2^{-i}}{1-2^{-m}}\Big)=\frac{1}{4}\frac{2^{-i-1}}{1-2^{-m}}$. Putting $\eta=\eta_{m-1}$ in (\ref{SB7}) we get
\begin{align*}
    \Big(\fint_{B_{r_{m}}(x_0)}|\Tilde{u}|^{\kappa^m\rho}w\;dx\Big)^\frac{1}{\kappa^m\rho}&\leq \Big(C2^{m(np+sp)}\Big)^\frac{1}{\kappa^{m-1}\rho}\Big(\fint_{B_{r_{m-1}}(x_0)}\Tilde{u}^{\kappa^{m-1}\rho}w~\;dx\Big)^\frac{1}{\kappa^{m-1}\rho}\nonumber\\
    &\leq C^{\frac{1}{\rho}\sum_{i=0}^{m-1}\frac{1}{\kappa^i}}2^{(np+sp)\sum_{i=0}^{m}\frac{i}{\kappa^{i-1}}}\Big(\fint_{B_{r_0}(x_0)}\Tilde{u}^{\rho}w~\;dx\Big)^\frac{1}{\rho}\nonumber\\
    &\leq C\Big(\fint_{B_{r_0}(x_0)}\Tilde{u}^{p_0}w~\;dx\Big)^\frac{1}{p_0},
\end{align*}
for some constant $C=C(n,p,q,s,l,M,\lambda,\Lambda,[w]_p)>0$. Here, in the last inequality we used H\"{o}lder's inequality with exponent $\frac{p_0}{\rho}\geq 1$. Consequently,   
\begin{align}\label{SB10}
    \Big(\fint_{B_{\frac{r}{2}}(x_0)}|\Tilde{u}|^{l}w\;dx\Big)^\frac{1}{l}&\leq C\Big(\fint_{B_{\frac{3r}{4}}(x_0)}\Tilde{u}^{p_0}w~\;dx\Big)^\frac{1}{p_0},
\end{align}
for some constant $C=C(n,p,q,s,\lambda,\Lambda,l,[w]_p,M)>0$.
Recalling the definition $\Tilde{u}$ into (\ref{SB10}), we have
\begin{align*}
    \Big(\fint_{B_{\frac{r}{2}}(x_0)}u^{l}~w\;dx\Big)^\frac{1}{l}&\leq C\Big(\fint_{B_{\frac{3r}{4}}(x_0)}u^{p_0}~w~\;dx\Big)^\frac{1}{p_0}+Ct,
\end{align*}
for some constant $C=C(n,p,q,s,\lambda,\Lambda,l,[w]_p,M)$.
Using Lemma \ref{WHI0} and (\ref{SB13}), the above inequality yields that there exists a positive constant $C=C(n,p,q,s,\lambda,\Lambda,l,[w]_p,M)$ such that
\begin{align*}
    \Big(\fint_{B_{\frac{r}{2}}(x_0)}u^{l}~w\;dx\Big)^\frac{1}{l}&\leq  C\Big\{\inf_{B_\frac{r}{2}(x_0)}u+\Big(\frac{r}{R}\Big)^{sp'}\Tail(u_-;x_0,R)\nonumber\\
    &+r^{sp'}\Big(\fint_{B_{8r}(x_0)}\Big(\frac{|f|}{w}\Big)^qw\;dx\Big)^\frac{1}{q(p-1)}\Big\}+C\xi,
\end{align*}
for every $\xi>0$. Taking $\xi\to 0$, we obtain our desired result.
\end{proof}

\subsection{Semicontinuity}
\begin{proof}[Proof of Theorem \ref{lowersemi}]
    Due to Proposition \cite[Proposition 3.8]{BG26}, the result follows from Lemma \ref{DGL}.
\end{proof}

\begin{proof}[Proof of Corollary \ref{upper}]
Since $u$ is weak subsolution of equation (\ref{ME}), $v=-u$ is a weak supersolution of $$(-\De_{p,w})^sv=-\mathcal{F}(x,-v)\text{ in }\Omega.$$
Moreover, $v$ is bounded below in $\R^n$. Hence, by using Theorem \ref{lowersemi}, we can conclude that $u$ is upper semicontinuous. This completes the proof.
\end{proof}

\section*{Acknowledgement} Sanjit Biswas is supported by the Anusandhan National Research Foundation (ANRF), Government of India, under the National Postdoctoral Fellowship (NPDF) scheme (File No. PDF/2026/000140). Prashanta Garain acknowledges the financial support of the Anusandhan National Research Foundation (ANRF), India, under the ARG-MATRICS grant, File No. ANRF/ARGM/2025/001315/MTR.

\end{document}